\documentclass[pdflatex,sn-mathphys-num]{sn-jnl}

\usepackage{graphicx}%
\usepackage{multirow}%
\usepackage{amsmath,amssymb,amsfonts}%
\usepackage{amsthm}%
\usepackage{mathtools}%
\usepackage{mathrsfs}%
\usepackage{xcolor}%
\usepackage{booktabs}%
\usepackage{enumitem}%

\theoremstyle{thmstyleone}%
\newtheorem{theorem}{Theorem}%
\newtheorem{lemma}{Lemma}%
\newtheorem{proposition}{Proposition}%
\newtheorem{corollary}{Corollary}%
\newtheorem{conjecture}{Conjecture}%
\theoremstyle{thmstyletwo}%
\newtheorem{remark}{Remark}%
\theoremstyle{thmstylethree}%
\newtheorem{problem}{Problem}%

\numberwithin{equation}{section}
\allowdisplaybreaks
\DeclareMathOperator{\sgn}{sgn}
\newcommand{\W}{W_2^{(3,2)}(0,1)}
\newcommand{\Ws}{W_2^{(3,2)*}(0,1)}

\newcommand{\E}{\varepsilon_{[0,1]}}
\newcommand{\cA}{\mathcal{A}}
\newcommand{\cB}{\mathcal{B}}
\newcommand{\fix}[1]{#1}
\newcommand{\yangi}[1]{#1}

\begin{document}

\title[Exponentially fitted optimal quadrature with derivative]{An Exponentially Fitted Optimal Quadrature Formula With First Derivative in the Space $W_2^{(3,2)}(0,1)$}

\author[1,2,3]{\fnm{Abdullo R.} \sur{Hayotov}}\email{hayotov@mail.ru}

\author*[3,1]{\fnm{Sarvarbek Z.} \sur{Polvonov}}\email{sarvarbek.polvonov@tiumail.uz}

\affil[1]{\orgdiv{Laboratory of Computational Mathematics}, \orgname{V.I. Romanovskiy Institute of Mathematics, Uzbekistan Academy of Sciences}, \orgaddress{\street{9, University str.}, \city{Tashkent}, \postcode{100174}, \country{Uzbekistan}}}

\affil[2]{\orgdiv{School of Engineering}, \orgname{Central Asian University}, \orgaddress{\street{264, Milliy bog str.}, \city{Tashkent}, \postcode{111221}, \country{Uzbekistan}}}

\affil*[3]{\orgdiv{Department of Exact Sciences and Digital Technologies}, \orgname{Tashkent International University}, \orgaddress{\street{7, Kichik halqa yuli str.}, \city{Tashkent}, \postcode{100084}, \country{Uzbekistan}}}

\abstract{We study a quadrature formula that uses the values of a function and its first derivative at equally spaced nodes. We construct this formula in the Hilbert space $\W$. The weights of the function values are the weights of the trapezoidal rule. We choose the weights of the derivative values so that the norm of the error functional in the dual space $\Ws$ is as small as possible. First, we find the squared norm of the error functional and show that its minimization leads to a system of linear equations with a unique solution. We solve this system by the Sobolev method, using the discrete analogue of the operator $\frac{d^4}{dx^4}-\sigma^2\frac{d^2}{dx^2}$, and obtain explicit formulas for the optimal weights. The resulting formula is exact for the functions $1$, $x$ and $e^{-\sigma x}$. Numerical results confirm the analytical formulas and show that the norm of the error functional is of order $h^3$. They also suggest that the main term of the error is $\frac{h^4}{720}\big[\varphi'''+\sigma\varphi''\big]_0^1$. We show how to choose $\sigma$ so that this term vanishes, using only the values of the function and its first derivative at the nodes. With this choice of $\sigma$, the order of the formula rises from four to five. For polynomial, rational and logarithmic functions, the error is then much smaller than the errors of Simpson's rule, the two-point Gauss rule and the Euler--Maclaurin formula.}



\maketitle

\section{Introduction}\label{sec:intro}

To construct  quadrature formulas one has to choose the nodes and the weights attached to them. Such formulas are needed not only for computing definite integrals, but also as a building block in numerical methods for differential and integral equations. There are many ways to construct them. The variational approach has proved particularly fruitful: the formula is chosen so that it minimizes a functional that measures the quality of the approximation.

How accurate a formula is depends on both its weights and nodes. If both are chosen so that the norm of the error functional is minimal, we speak of the Nikolsky problem. It goes back to S.M. Nikolsky~\cite{Nikolsky1950}, and a formula obtained by this way is called optimal in the sense of Nikolsky; later developments can be found in~\cite{BlagaComan2007,Bojanov2005,Nikolsky1988} and the literature cited there. If the nodes are fixed in advance and only the weights are optimized, we arrive at the Sard problem, and the corresponding formula is called optimal in the sense of Sard~\cite{Sard1949,Sard1948,SardBook}.

For the Sard problem in Hilbert and Sobolev spaces, S.L. Sobolev proposed a method based on the discrete analogue of a differential operator~\cite{Sobolev1974,SobolevVaskevich1997,Sobolev2006}. With this method, optimal quadrature formulas were found and their errors were estimated in $L_2^{(m)}(0,1)$, $W_2^{(m,m-1)}(0,1)$ and in several related spaces~\cite{ShadimetovHayotov2011,ShadimetovHayotov2014,HayotovMilovanovicShadimetov2015,ZhangNovak2019}. The same ideas were later applied to Fourier integrals~\cite{HayotovJeonLee2020,HayotovKurbonnazarovPolvonov2024}, to weighted and fractional integrals~\cite{HayotovBabaev2024,HayotovBabaev2023,HayotovBabaev2023JMS,Babaev2024,HayotovBabaev2025}, to singular integrals of Cauchy and Hadamard type~\cite{AkhmedovHayotovShadimetov2018,AkhmedovShadimetov2021,AkhmedovShadimetov2022,ShadimetovAkhmedov2022}, to integrals of strongly oscillating functions~\cite{ShadimetovDavlatovaMamatova2024}, and to the approximate solution of integral equations~\cite{ShadimetovDaliev2022}. Quadrature and interpolation formulas that are exact for hyperbolic, trigonometric and exponential functions were obtained in~\cite{HayotovKurbonnazarovPolvonov2024,BabaevDavronovAbdullaevPolvonov2023,HayotovBabaevAbduakhadovDavronov2024}; in the last of these works the $\varphi$-function method~\cite{CatinasComan2006} was used. An optimal formula with multiple nodes in a Hilbert space was constructed in~\cite{Polvonov2026}.

Formulas that also use derivative values deserve special attention, since they reach a high order of accuracy with relatively few nodes. \fix {Zhensykbaev~\cite{Zhensykbaev1982} showed that in $L_2^{(m)}(0,1)$} the Euler--Maclaurin formula is optimal among formulas with derivatives, while sequential optimization in this setting was considered in~\cite{AkhmedovMamatovaNuraliyev2018,Shadimetov2018}. Optimal formulas of Euler--Maclaurin type in Sobolev spaces were derived in~\cite{ShadimetovHayotovNuraliev2013,ShadimetovHayotovNuraliev2016}. In~\cite{HayotovRasulov2020} the authors kept the trapezoidal weights for the function values, optimized only the weights of the derivative values in $W_2^{(2,1)}(0,1)$, and proved that the resulting formula has a smaller error than the Euler--Maclaurin formula. The same strategy was recently applied in $W_2^{(2,1)}(t,1)$ to weakly singular Riemann--Liouville integrals~\cite{HayotovBabaev2025}. Other formulas with derivatives can be found in~\cite{HayotovKhayrievAzatov2023,KuzievMamajonov2026,Mahesar2022}.

Here we take the next step and work in the space $\W$, whose norm is generated by the operator $\frac{d^3}{dx^3}+\sigma\frac{d^2}{dx^2}$. The norm vanishes exactly on $\operatorname{span}\{1,x,e^{-\sigma x}\}$. As a result, the formula we obtain is tuned not to polynomials but to functions with an exponential component, which are typical for problems with damping, relaxation or boundary layers. Our main results are the following.
\begin{enumerate}[label=(\roman*),leftmargin=*]
\item We write the squared norm of the error functional in $\Ws$ in a form free of integrals (Lemma~\ref{lem:norm}) and prove that the set of optimal coefficients exists and is unique (Theorem~\ref{thm:unique}).
\item Using the Sobolev method, we find explicit formulas for the optimal coefficients, which can be evaluated in $O(N)$ operations (Theorem~\ref{thm:main}).
\item We show that the formula is exact for $\operatorname{span}\{1, x, e^{-\sigma x}\}$ and that the cases $\sigma$ and $-\sigma$ are related by a reflection (Theorem~\ref{thm:exact}, Proposition~\ref{prop:reflect}).
\item Computations confirm these results; they also show how the norm and the leading error term behave for small $h$, and lead to a simple rule for choosing $\sigma$.
\end{enumerate}

The rest of the paper is organized as follows. In Section~\ref{sec:aux} we give some auxiliary results, and in Section~\ref{sec:problem} we state the problem. In Section~\ref{sec:norm} we find the norm of the error functional. In Section~\ref{sec:extremum} we show that the problem of minimizing this norm leads to a system of linear equations, and we prove that this system has a unique solution. In Section~\ref{sec:D2} we study the discrete analogue of the differential operator, and in Section~\ref{sec:rhs} we calculate the right-hand sides of the system and introduce some notation. In Section~\ref{sec:algorithm} we solve the system by the Sobolev method, and in Section~\ref{sec:main} we use this solution to obtain explicit formulas for the optimal coefficients. In Section~\ref{sec:exact} we show that the formula is exact for the functions $1$, $x$, $e^{-\sigma x}$ and discuss its symmetry. Finally, in Section~\ref{sec:numerics} we present the numerical results.

\section{Auxiliary Results}\label{sec:aux}

Throughout the paper we assume that $\sigma\in\mathbb{R}\setminus\{0\}$. By $\W$ we denote the space of functions $\varphi:[0,1]\to\mathbb{R}$ whose second derivative is absolutely continuous and whose third derivative belongs to $L_2(0,1)$. The inner product in this space is given by
\begin{equation}\label{eq:inner}
\langle\varphi,\psi\rangle=\int_0^1\big(\varphi'''(x)+\sigma\varphi''(x)\big)\big(\psi'''(x)+\sigma\psi''(x)\big)dx
\end{equation}
and the norm is
\begin{equation}\label{eq:normdef}
\|\varphi\|_{W_2^{(3,2)}}=\left(\int_0^1\big(\varphi'''(x)+\sigma\varphi''(x)\big)^2dx\right)^{1/2}.
\end{equation}
We note that every solution of the equation $\varphi'''+\sigma\varphi''=0$ has the form $\varphi(x)=p_0+p_1x+d\,e^{-\sigma x}$, so $\|\varphi\|_{\W}=0$ for $\varphi\in\operatorname{span}\{1,x,e^{-\sigma x}\}$. As usual in this theory~\cite{Sobolev1974,ShadimetovHayotov2014}, functions that differ by an element of this span are identified, and~\eqref{eq:normdef} becomes a norm on the resulting space.

The following functions will be used repeatedly:
\begin{align}
G_3(x)&=\frac{\sgn x}{2\sigma^5}\Big(\sinh\sigma x-\sigma x-\frac{(\sigma x)^3}{3!}\Big),\label{eq:G3}\\
G_3'(x)&=\frac{\sgn x}{2\sigma^4}\Big(\cosh\sigma x-1-\frac{(\sigma x)^2}{2}\Big),\qquad
G_2(x)=G_3''(x)=\frac{\sgn x}{2\sigma^3}\big(\sinh\sigma x-\sigma x\big).\label{eq:G2}
\end{align}
We note that $G_3$ and $G_2$ are even functions and $G_3'$ is odd function. Up to constant factors, $G_2$ is the fundamental solution of $\frac{d^4}{dx^4}-\sigma^2\frac{d^2}{dx^2}$ and $G_3$ is that of $\frac{d^6}{dx^6}-\sigma^2\frac{d^4}{dx^4}$. We also need the primitives
\begin{equation}\label{eq:Phi}
\begin{gathered}
\Phi_1(t)=\frac{1}{2\sigma^6}\Big(\cosh\sigma t-1-\frac{(\sigma t)^2}{2}-\frac{(\sigma t)^4}{24}\Big),\\
\Phi_2(t)=\frac{1}{2\sigma^7}\Big(\sinh\sigma t-\sigma t-\frac{(\sigma t)^3}{6}-\frac{(\sigma t)^5}{120}\Big),
\end{gathered}
\end{equation}
for which $\Phi_1'=G_3$ and $\Phi_2'=\Phi_1$ when $t\ge0$, and $\Phi_1(0)=\Phi_2(0)=0$.

The convolution of two functions of a discrete argument is defined, following~\cite{Sobolev1974}, by
\[
f(h\beta)*g(h\beta)=\sum_{\gamma=-\infty}^{\infty}f(h\beta-h\gamma)\,g(h\gamma).
\]
Finally, recall the weights of the trapezoidal rule with step $h=1/N$:
\begin{equation}\label{eq:C0}
C_{0,0}=C_{N,0}=\frac h2,\qquad C_{\beta,0}=h,\quad \beta=1,2,\dots,N-1.
\end{equation}

\section{Statement of the Problem}\label{sec:problem}

We consider a quadrature formula of the form
\begin{equation}\label{eq:qf}
\int_0^1\varphi(x)\,dx\cong\sum_{\beta=0}^{N}C_{\beta,0}\,\varphi(h\beta)+\sum_{\beta=0}^{N}C_{\beta,1}\,\varphi'(h\beta)
\end{equation}
in the space $\W$. Here $h=1/N$, $N\in\mathbb{N}$, the weights $C_{\beta,0}$ are those of~\eqref{eq:C0}, and the $C_{\beta,1}$ are to be determined. Following~\cite{HayotovRasulov2020,HayotovBabaev2025}, we optimize sequentially: the trapezoidal weights are left unchanged, and the formula is optimized only with respect to the weights $C_{\beta,1}$ of the derivative values.

The difference
\begin{equation}\label{eq:error}
\begin{gathered}
(\ell,\varphi) := \int_{-\infty}^{\infty}\ell(x)\varphi(x)\,dx \\
= \int_0^1\varphi(x)\,dx - \sum_{\beta=0}^{N}C_{\beta,0}\varphi(h\beta) - \sum_{\beta=0}^{N}C_{\beta,1}\varphi'(h\beta)
\end{gathered}
\end{equation}
is the \emph{error} of formula~\eqref{eq:qf}, and
\begin{equation}\label{eq:ell}
\ell(x)=\E(x)-\sum_{\beta=0}^{N}C_{\beta,0}\,\delta(x-h\beta)+\sum_{\beta=0}^{N}C_{\beta,1}\,\delta'(x-h\beta)
\end{equation}
is its \emph{error functional}, an element of the dual space $\Ws$. In~\eqref{eq:ell}, $\E(x)$ denotes the characteristic function of $[0,1]$ and $\delta(x)$ is the Dirac delta-function.

The Cauchy-Schwarz inequality gives
\[
|(\ell,\varphi)|\le\|\varphi\|_{W_2^{(3,2)}}\cdot\|\ell\|_{W_2^{(3,2)*}},\qquad $$where $$
\|\ell\|_{W_2^{(3,2)*}}=\sup_{\|\varphi\|\neq0}\frac{|(\ell,\varphi)|}{\|\varphi\|_{W_2^{(3,2)}}}.
\]
Clearly, $\|\ell\|_{W_2^{(3,2)*}}$ can be finite only if $\ell$ vanishes on all functions of $\operatorname{span}\{1, x, e^{-\sigma x}\}$, that is,
\begin{equation}\label{eq:orth}
(\ell,1)=0,\qquad(\ell,x)=0,\qquad \text{and  } (\ell,e^{-\sigma x})=0.
\end{equation}
The first of these equalities is satisfied, because the trapezoidal weights satisfy the equality $\sum\limits_{\beta=0}^N C_{\beta,0} = 1$. Since also $\sum\limits_{\beta=0}^N C_{\beta,0}h\beta=\frac12$, the second one of (3,4) is equivalent to following equation
\begin{equation}\label{eq:cond1}
\sum_{\beta=0}^{N}C_{\beta,1}=0.
\end{equation}
For the third one, we compute
\[
(\ell,e^{-\sigma x}) = \frac{1-e^{-\sigma}}{\sigma} - \sum_{\beta=0}^N C_{\beta,0}e^{-\sigma h\beta} + \sigma\sum_{\beta=0}^N C_{\beta,1}e^{-\sigma h\beta}.
\]
Setting this equal to zero, we get
\begin{equation}\label{eq:cond2}
\sum_{\beta=0}^{N}C_{\beta,1}e^{-\sigma h\beta}=H_1,
\end{equation}
\noindent where
\[
H_1=\frac{1}{\sigma}\sum_{\beta=0}^{N}C_{\beta,0}e^{-\sigma h\beta}+\frac{e^{-\sigma}-1}{\sigma^2}.
\]
For $N\ge2$, conditions~\eqref{eq:cond1}--\eqref{eq:cond2} leave infinitely many choices of the unknowns $C_{\beta,1}$, and we want the one for which the quantity $\|\ell\|_{\Ws}$ is smallest. This leads to two problems.

\begin{problem}\label{prob:1}
Find the norm of the error functional $\ell$ of formula~\eqref{eq:qf} in the space $W_2^{(3,2)*}$.
\end{problem}

\begin{problem}\label{prob:2}
Find coefficients $\mathring{C}_{\beta,1}$ that minimize the quantity $\|\ell\|_{W_2^{(3,2)*}}$ subject to~\eqref{eq:cond1}--\eqref{eq:cond2}, and compute
\[
\big\|\mathring{\ell}\big\|_{W_2^{(3,2)*}}=\inf_{C_{\beta,1}}\|\ell\|_{W_2^{(3,2)*}}.
\]
\end{problem}
We call $\mathring\ell$ the error functional of the \emph{optimal quadrature formula} in $W_2^{(3,2)}$, and $\mathring C_{\beta,1}$ the \emph{optimal coefficients}. To keep the notation simple, the optimal coefficients will again be written as $C_{\beta,1}$.

\begin{remark}
The Euler--Maclaurin formula $\int_0^1\varphi\,dx\approx\sum\limits_{\beta=0}^N C_{\beta,0}\varphi(h\beta)+\frac{h^2}{12}\big(\varphi'(0)-\varphi'(1)\big)$ is of the form~\eqref{eq:qf}, but it does not satisfy equation ~\eqref{eq:cond2}.
\end{remark}

\section{Estimation of the Error Functional of the Quadrature Formula}\label{sec:norm}

We start with Problem~\ref{prob:1}. By the Riesz representation theorem (see, e.g.,~\cite[Theorem 2.5.8]{AtkinsonHan2009}), there is a function $\psi_\ell\in\W$, the extremal function for $\ell$~\cite{ShadimetovHayotov2014}, such that $(\ell,\varphi)=\langle\psi_\ell,\varphi\rangle$ for every  $\varphi$ from $W_2^{(3,2)}$. Integration by parts together with~\eqref{eq:orth} gives (cf.~\cite{ShadimetovHayotov2014,HayotovRasulov2020})
\begin{equation}\label{eq:extremal}
\psi_\ell(x)=-\ell(x)*G_3(x)+d\,e^{-\sigma x}+p_0+p_1x,
\end{equation}
where $\ell*G_3$ is the convolution of $\ell$ and $G_3$, and $G_3$ is defined by~\eqref{eq:G3}. Then, using~\eqref{eq:orth}, we have
\[
\|\ell\|_{W_2^{(3,2)*}}^2=(\ell,\psi_\ell)=-(\ell,\ell*G_3).
\]
From~\eqref{eq:ell} and the rules $\int\limits_{-\infty}^{+\infty}\delta(y-a)g(y)dy=g(a)$, $\int\limits_{-\infty}^{+\infty}\delta'(y-a)g(y)dy=-g'(a)$ we get
\begin{equation}\label{eq:ellG3}
(\ell*G_3)(x)=\int_0^1G_3(x-y)\,dy-\sum_{\gamma=0}^{N}C_{\gamma,0}G_3(x-h\gamma)+\sum_{\gamma=0}^{N}C_{\gamma,1}G_3'(x-h\gamma).
\end{equation}

\begin{lemma}\label{lem:norm}
The squared norm of the error functional~\eqref{eq:ell} has the form
\begin{equation}\label{eq:norm2}
\|\ell\|_{W_2^{(3,2)*}}^2=\sum_{\beta=0}^{N}\sum_{\gamma=0}^{N}C_{\beta,1}C_{\gamma,1}G_2(h\beta-h\gamma)-2\sum_{\beta=0}^{N}C_{\beta,1}F_1(h\beta)+K_0,
\end{equation}
provided that the conditions ~\eqref{eq:orth} hold. Here
\begin{gather}
F_1(h\beta) = \int_0^1 G_3'(x-h\beta)\,dx + \sum_{\gamma=0}^{N} C_{\gamma,0}G_3'(h\beta-h\gamma), \label{eq:F1def} \\
K_0 = -\sum_{\beta=0}^{N}\sum_{\gamma=0}^{N} C_{\beta,0}C_{\gamma,0}G_3(h\beta-h\gamma) + 2\sum_{\beta=0}^{N} C_{\beta,0}\big(\Phi_1(h\beta) + \Phi_1(1-h\beta)\big) - 2\Phi_2(1). \label{eq:K0}
\end{gather}
\end{lemma}

\begin{proof}
Put $g=\ell*G_3$. By~\eqref{eq:error}, $(\ell,g)=\int_0^1g\,dx-\sum\limits_{\beta=0}^N C_{\beta,0}g(h\beta)-\sum\limits_{\beta=0}^N C_{\beta,1}g'(h\beta)$. We insert~\eqref{eq:ellG3} and its derivative $g'(x)=\int_0^1G_3'(x-y)dy-\sum\limits_{\gamma=0}^N C_{\gamma,0}G_3'(x-h\gamma)+\sum\limits_{\gamma=0}^N C_{\gamma,1}G_2(x-h\gamma)$. Because $G_3$ is even and $G_3'$ is odd function, the two terms that are linear in $C_{\beta,0}$ are equal, the same is true for the two terms linear in $C_{\beta,1}$ and for the two mixed sums $\sum\limits_{\beta=0}^N\sum\limits_{\gamma=0}^N C_{\beta,1}C_{\gamma,0}G_3'(h\beta-h\gamma)$. After collecting a line  terms and using due equality $\|\ell\|^2=-(\ell,g)$, we arrive at~\eqref{eq:norm2} with
\begin{align*}
K_0={}&-\int_0^1\!\!\int_0^1G_3(x-y)\,dx\,dy+2\sum_{\beta=0}^N C_{\beta,0}\int_0^1G_3(x-h\beta)\,dx\\
&-\sum_{\beta=0}^N\sum_{\gamma=0}^N C_{\beta,0}C_{\gamma,0}G_3(h\beta-h\gamma).
\end{align*}

It remains to note that, since $G_3$ is even function, $\int_0^1G_3(x-a)\,dx=\Phi_1(a)+\Phi_1(1-a)$ for $0\le a\le1$ and $\int_0^1\!\int_0^1G_3(x-y)\,dx\,dy=2\Phi_2(1)$, which directly yields~\eqref{eq:K0}.
\end{proof}
Thus, Problem~\ref{prob:1} is completely solved.

\section{The Extremum of the Error Functional Norm}\label{sec:extremum}

Having solved Problem~\ref{prob:1}, we now turn to Problem~\ref{prob:2}. To minimize~\eqref{eq:norm2} subject to~\eqref{eq:cond1}--\eqref{eq:cond2}, we construct the Lagrange function
\[
\Lambda(C_{0,1},\dots,C_{N,1},\cA,\cB)=\|\ell\|^2_{\Ws}+2\cA\sum_{\beta=0}^{N}C_{\beta,1}+2\cB\Big(\sum_{\beta=0}^{N}C_{\beta,1}e^{-\sigma h\beta}-H_1\Big).
\]
Because $G_2$ is an even function, $\frac{\partial}{\partial C_{\beta,1}}\sum\limits_{\mu=0}^{N}\sum\limits_{\gamma=0}^{N}C_{\mu,1}C_{\gamma,1}G_2(h\mu-h\gamma)=2\sum\limits_{\gamma=0}^{N} C_{\gamma,1}G_2(h\beta-h\gamma)$. Setting the derivatives of $\Lambda$ with respect to $C_{\beta,1}$ ($\beta=0,1,\dots,N$), $\cA$, and $\cB$ equal to zero, we obtain the linear system
\begin{align}
&\sum_{\gamma=0}^{N}C_{\gamma,1}G_2(h\beta-h\gamma)+\cA+\cB\,e^{-\sigma h\beta}=F_1(h\beta),\qquad\beta=0,1,\dots,N,\label{eq:sys1}\\
&\sum_{\gamma=0}^{N}C_{\gamma,1}=0,\label{eq:sys2}\\
&\sum_{\gamma=0}^{N}C_{\gamma,1}e^{-\sigma h\gamma}=H_1.\label{eq:sys3}
\end{align}
Before solving this system, we make sure that it has exactly one solution and that this solution is indeed the minimizer.
\fix{
\begin{theorem}\label{thm:unique}
Let $\sigma\neq0$ and $N\ge1$. Then system~\eqref{eq:sys1}--\eqref{eq:sys3} is uniquely solvable, and the coefficients $C_{\beta,1}$ of its solution give the unique minimum of $\|\ell\|^2_{\Ws}$ under the conditions~\eqref{eq:cond1}--\eqref{eq:cond2}.
\end{theorem}

\begin{proof}
Let $\mathbf{c}=(C_{0,1},\dots,C_{N,1})^{\top}$, $\mathcal{G}=\big(G_2(h\beta-h\gamma)\big)_{\beta,\gamma=0}^{N}$, $\mathbf{f}=\big(F_1(h\beta)\big)_{\beta=0}^N$, and let $E$ be the $(N+1)\times2$ matrix whose columns are $(1,\dots,1)^{\top}$ and $(e^{-\sigma h\beta})_{\beta=0}^{N}$. In this notation~\eqref{eq:norm2} becomes $\|\ell\|^2=\mathbf{c}^{\top}\mathcal{G}\mathbf{c}-2\mathbf{c}^{\top}\mathbf{f}+K_0$, the constraints~\eqref{eq:cond1}--\eqref{eq:cond2} become $E^{\top}\mathbf{c}=(0,H_1)^{\top}$, and the matrix of~\eqref{eq:sys1}--\eqref{eq:sys3} is $\left(\begin{smallmatrix}\mathcal{G}&E\\E^{\top}&0\end{smallmatrix}\right)$.

\emph{Step 1: $\mathcal{G}$ is positive definite on $V=\{\mathbf{c}:E^{\top}\mathbf{c}=0\}$.} Take $\mathbf{c}\in V$ and consider $\ell_1(x)=\sum\limits_{\beta=0}^NC_{\beta,1}\delta'(x-h\beta)$, so that $(\ell_1,\varphi)=-\sum\limits_{\beta=0}^N C_{\beta,1}\varphi'(h\beta)$. For $\mathbf{c}\in V$ we have $(\ell_1,1)=(\ell_1,x)=(\ell_1,e^{-\sigma x})=0$, hence $\ell_1\in\Ws$. The computation of Section~\ref{sec:norm}, carried out with $C_{\beta,0}=0$ and without the term $\E$, gives $\|\ell_1\|^2_{\Ws}=-(\ell_1,\ell_1*G_3)=\mathbf{c}^{\top}\mathcal{G}\mathbf{c}$. Suppose $\mathbf{c}^{\top}\mathcal{G}\mathbf{c}=0$. Then $\ell_1=0$, i.e. $\sum\limits_{\beta=0}^N C_{\beta,1}\varphi'(h\beta)=0$ for every $\varphi\in\W$. Choosing $\varphi\in C^\infty(0,1)\subset\W$ with $\varphi'(h\beta_0)=1$ and $\varphi'(h\beta)=0$ for $\beta\neq\beta_0$, we see that $C_{\beta_0,1}=0$. Since $\beta_0$ is arbitrary, $\mathbf{c}=0$.

\emph{Step 2: $E$ has full column rank.} Indeed, for $N\ge1$ and $\sigma\neq0$ the first two rows of $E$, namely $(1,1)$ and $(1,e^{-\sigma h})$, are already linearly independent.

\emph{Step 3: the matrix is nonsingular.} Assume $\mathcal{G}\mathbf{c}+E\boldsymbol{\mu}=0$ and $E^{\top}\mathbf{c}=0$. Then $\mathbf{c}\in V$ and $\mathbf{c}^{\top}\mathcal{G}\mathbf{c}=-(E^{\top}\mathbf{c})^{\top}\boldsymbol{\mu}=0$, so $\mathbf{c}=0$ by Step~1. Consequently $E\boldsymbol{\mu}=0$, and Step~2 gives $\boldsymbol{\mu}=0$. Thus the matrix of~\eqref{eq:sys1}--\eqref{eq:sys3} is nonsingular, and the system has exactly one solution.

\emph{Step 4: the solution is the minimizer.} By Step~2 the constraint set $\{\mathbf{c}:E^{\top}\mathbf{c}=(0,H_1)^{\top}\}$ is not empty; it is an affine subspace of the form $\mathbf{c}_*+V$. On this set $\|\ell\|^2$ is a quadratic function, and its quadratic part $\mathbf{v}^{\top}\mathcal{G}\mathbf{v}$, $\mathbf{v}\in V$, is positive definite by Step~1. A strictly convex quadratic function on an affine subspace has a unique minimizer, and this minimizer is described by the Lagrange conditions~\eqref{eq:sys1}--\eqref{eq:sys3}.
\end{proof}
}

\section{The Discrete Analogue of the Differential Operator}\label{sec:D2}

As in~\cite{Sobolev1974,SobolevVaskevich1997}, we recall $D_2(h\beta)$ the discrete analogue of the operator $\frac{d^4}{dx^4}-\sigma^2\frac{d^2}{dx^2}$ if
\begin{equation}\label{eq:D2def}
D_2(h\beta)*G_2(h\beta)=\delta_d(h\beta),\qquad
\delta_d(h\beta)=\begin{cases}1,&\beta=0,\\0,&\beta\neq0.\end{cases}
\end{equation}
where $G_2(h\beta)$ is the discrete argument function corresponding to the function $G_2(x)$.
In this section $\sigma \neq 0$ and write $q=e^{\sigma h}$. Put
\begin{gather*}
p_2=1-e^{2\sigma h}+2\sigma h\,e^{\sigma h},\qquad p_1=2\big(e^{2\sigma h}-1\big)-2\sigma h\big(1+e^{2\sigma h}\big),\\
K_1=2e^{\sigma h}+\big(1+e^{2\sigma h}\big)+\frac{e^{\sigma h}p_1}{p_2},\qquad
A_1=\frac{(\lambda_1-1)\big(\lambda_1(1+e^{2\sigma h})-e^{\sigma h}(\lambda_1^2+1)\big)}{\lambda_1+1},
\end{gather*}
Here $\lambda_1=\big(-p_1-\sqrt{p_1^2-4p_2^2}\big)/(2p_2)$ is the root of the polynomial $\mathcal{P}_2(\lambda)=p_2\lambda^2+p_1\lambda+p_2$ that satisfies $|\lambda_1|<1$. For small $h$,
\begin{equation}\label{eq:lambda}
\lambda_1=\sqrt3-2+\Big(\frac{\sqrt3}{15}-\frac{1}{10}\Big)(\sigma h)^2+O(h^4).
\end{equation}

\begin{theorem}\label{thm:D2}
The discrete analogue $D_2(h\beta)$ of $\frac{d^4}{dx^4}-\sigma^2\frac{d^2}{dx^2}$ satisfying equation~\eqref{eq:D2def} has the form
\begin{equation}\label{eq:D2}
D_2(h\beta)=\frac{2\sigma^3}{p_2}
\begin{cases}
A_1\lambda_1^{|\beta|-1}, & |\beta|\ge2,\\[2pt]
-e^{\sigma h}+A_1, & |\beta|=1,\\[2pt]
K_1+\dfrac{A_1}{\lambda_1}, & \beta=0.
\end{cases}
\end{equation}
The discrete argument function $D_2(h\beta)$ satisfies the following equations:
\begin{equation}\label{eq:D2prop}
D_2*1=0,\qquad D_2*(h\beta)=0,\qquad D_2*e^{\sigma h\beta}=0,\qquad D_2*e^{-\sigma h\beta}=0,\qquad D_2*G_2=\delta_d.
\end{equation}
\end{theorem}

We note that formula~\eqref{eq:D2} follows from Theorem~4.1 of~\cite{HayotovKuldoshev2022} when $m=2$ .
\section{Some simplifications and notations}\label{sec:rhs}

In this section, we evaluate the right-hand sides $H_1$ and
$F_1(h\beta)$ of system~\eqref{eq:sys1}--\eqref{eq:sys3}
using the trapezoidal weights~\eqref{eq:C0}.
\yangi{Throughout the section $\sigma\neq0$, $N\ge1$, $h=1/N$, and we use the notation
\begin{equation}\label{eq:kappa0}
q=e^{\sigma h},\qquad
\kappa_0=\frac{h}{2}\,\frac{e^{\sigma h}+1}{e^{\sigma h}-1}=\frac h2\coth\frac{\sigma h}{2}.
\end{equation}}

\begin{lemma}\label{lem:H1}
With the trapezoidal weights~\eqref{eq:C0},
\begin{equation}\label{eq:H1}
H_1=\frac{1-e^{-\sigma}}{2\sigma^2}
\left(\sigma h\,\frac{e^{\sigma h}+1}{e^{\sigma h}-1}-2\right)
=\frac{(1-e^{-\sigma})h^2}{12}+O(h^4),
\end{equation}
where the asymptotic relation holds as $h\to0$ for fixed $\sigma$.
\end{lemma}

\begin{proof}
\yangi{By definition~\eqref{eq:cond2},
\begin{equation}\label{eq:H1def}
H_1=\frac{1}{\sigma}\,\Sigma+\frac{e^{-\sigma}-1}{\sigma^2},
\qquad
\Sigma:=\sum_{\gamma=0}^{N}C_{\gamma,0}\,e^{-\sigma h\gamma}.
\end{equation}

\emph{Step 1: the sum $\Sigma$.}
Put $z=e^{-\sigma h}$. Since $\sigma\neq0$ and $h>0$, we have $z\neq1$; moreover, $hN=1$ gives $z^N=e^{-\sigma}$.
By~\eqref{eq:C0}, all weights are equal to $h$ except the two end weights, which are equal to $h/2$. Hence
\begin{align*}
\Sigma&=h\sum_{\gamma=0}^{N}z^\gamma-\frac{h}{2}\bigl(1+z^N\bigr)
=h\,\frac{1-z^{N+1}}{1-z}-\frac{h}{2}\bigl(1+z^N\bigr)\\
&=\frac{h\left[2\bigl(1-z^{N+1}\bigr)-\bigl(1+z^N\bigr)(1-z)\right]}{2(1-z)}.
\end{align*}
The numerator in square brackets simplifies as follows:
\[
2-2z^{N+1}-\bigl(1-z+z^N-z^{N+1}\bigr)=1+z-z^N-z^{N+1}=(1+z)(1-z^N)=(1+z)\bigl(1-e^{-\sigma}\bigr).
\]
Consequently, multiplying the numerator and the denominator by $e^{\sigma h}$,
\begin{equation}\label{eq:Sigma}
\Sigma=\frac{h(1+z)\bigl(1-e^{-\sigma}\bigr)}{2(1-z)}
=\frac{h\bigl(e^{\sigma h}+1\bigr)\bigl(1-e^{-\sigma}\bigr)}{2\bigl(e^{\sigma h}-1\bigr)}
=\kappa_0\bigl(1-e^{-\sigma}\bigr).
\end{equation}

\emph{Step 2: the closed form.}
Substituting~\eqref{eq:Sigma} into~\eqref{eq:H1def} and factoring out $\frac{1-e^{-\sigma}}{2\sigma^2}$, we get
\[
H_1=\frac{1-e^{-\sigma}}{2\sigma}\,h\,\frac{e^{\sigma h}+1}{e^{\sigma h}-1}-\frac{1-e^{-\sigma}}{\sigma^2}
=\frac{1-e^{-\sigma}}{2\sigma^2}\left(\sigma h\,\frac{e^{\sigma h}+1}{e^{\sigma h}-1}-2\right),
\]
which is the first equality in~\eqref{eq:H1}.

\emph{Step 3: the asymptotic form.}
Let $t=\sigma h$. Since $\frac{e^t+1}{e^t-1}=\coth\frac{t}{2}$, the expression in parentheses in~\eqref{eq:H1} equals $t\coth\frac{t}{2}-2$.
From the Laurent expansion $\coth u=\frac1u+\frac u3+O(u^3)$ with $u=t/2$ we obtain
\begin{gather*}
t\coth\frac t2=2+\frac{t^2}{6}+O(t^4),\\
t\coth\frac t2-2=\frac{\sigma^2h^2}{6}+O(h^4).
\end{gather*}
Multiplying by $\frac{1-e^{-\sigma}}{2\sigma^2}$ gives the second equality in~\eqref{eq:H1}.}
\end{proof}

\begin{lemma}\label{lem:F1}
For $\beta=0,1,\dots,N$, we have
\begin{equation}\label{eq:F1}
F_1(h\beta)=P\,e^{\sigma h\beta}+Q\,e^{-\sigma h\beta}+R\,h\beta+T,
\end{equation}
where
\begin{equation}\label{eq:PQRT}
\begin{gathered}
P=M(1+e^{-\sigma}),\qquad Q=-M(1+e^\sigma),\qquad
R=-\frac{h^2}{12\sigma^2},\qquad T=\frac{h^2}{24\sigma^2},\\
M=\frac{\sigma h(e^{\sigma h}+1)-2(e^{\sigma h}-1)}{8\sigma^5(e^{\sigma h}-1)}.
\end{gathered}
\end{equation}
\end{lemma}

\begin{proof}
\yangi{We split $F_1=F_{11}+F_{12}$ according to the two terms in~\eqref{eq:F1def} and set $X=h\beta\in[0,1]$. For brevity we also write
\[
E(X)=e^{\sigma X}\bigl(1+e^{-\sigma}\bigr)-e^{-\sigma X}\bigl(1+e^{\sigma}\bigr).
\]

\emph{Step 1: the term $F_{11}$.}
Since $G_3$ is even and $G_3''=G_2$ is integrable,
\[
F_{11}=\int_0^1G_3'(x-X)\,dx=G_3(1-X)-G_3(-X)=G_3(1-X)-G_3(X).
\]
Both arguments $1-X$ and $X$ are nonnegative, so by~\eqref{eq:G3}
\[
F_{11}=\frac{1}{2\sigma^5}\Big[\sinh\sigma(1-X)-\sinh\sigma X-\sigma(1-2X)-\frac{\sigma^3}{6}\big((1-X)^3-X^3\big)\Big].
\]
Here $\sinh\sigma(1-X)-\sinh\sigma X=\frac12e^{-\sigma X}(e^{\sigma}+1)-\frac12e^{\sigma X}(e^{-\sigma}+1)=-\frac12E(X)$ and $(1-X)^3-X^3=1-3X+3X^2-2X^3$. Therefore
\begin{equation}\label{eq:F11}
F_{11}=-\frac{E(X)}{4\sigma^5}
+\frac{X^3}{6\sigma^2}-\frac{X^2}{4\sigma^2}+\Big(\frac{1}{4\sigma^2}+\frac{1}{\sigma^4}\Big)X-\frac{1}{2\sigma^4}-\frac{1}{12\sigma^2}.
\end{equation}

\emph{Step 2: reduction of $F_{12}$ to trapezoidal sums.}
Put $g(t)=\frac{1}{2\sigma^4}\big(\cosh\sigma t-1-\frac{(\sigma t)^2}{2}\big)$. Then $G_3'(t)=\sgn t\cdot g(t)$ by~\eqref{eq:G2}, $g$ is even, and $g(0)=0$. Since $\sgn(X-h\gamma)=1$ for $\gamma<\beta$, $\sgn(X-h\gamma)=-1$ for $\gamma>\beta$, and the term with $\gamma=\beta$ is zero, we get
\[
F_{12}=\sum_{\gamma=0}^{N}C_{\gamma,0}\,G_3'(X-h\gamma)
=2\sum_{\gamma=0}^{\beta-1}C_{\gamma,0}\,g(X-h\gamma)-\sum_{\gamma=0}^{N}C_{\gamma,0}\,g(X-h\gamma).
\]
For $\gamma<\beta\le N$ the weight $C_{\gamma,0}$ equals $h/2$ if $\gamma=0$ and $h$ otherwise. Hence, adding the zero term corresponding to $\gamma=\beta$, we can write the first sum with the weights of the trapezoidal rule on $[0,X]$:
\begin{gather*}
\sum_{\gamma=0}^{\beta-1}C_{\gamma,0}\,g(X-h\gamma)=\sum_{\gamma=0}^{\beta}w_\gamma\,g(X-h\gamma)=:S(X),\\
w_0=w_\beta=\frac h2,\qquad w_\gamma=h\ \ (1\le\gamma\le\beta-1),
\end{gather*}
with $S(0)=0$. Thus
\begin{equation}\label{eq:F12S}
F_{12}=2S(X)-\sum_{\gamma=0}^{N}C_{\gamma,0}\,g(X-h\gamma).
\end{equation}

\emph{Step 3: the sums $S(X)$.}
Let $\beta\ge1$. For the trapezoidal weights $w_\gamma$ on $[0,X]$ the following sums are elementary:
\begin{gather*}
\sum_{\gamma=0}^{\beta}w_\gamma=X,\qquad
\sum_{\gamma=0}^{\beta}w_\gamma\,h\gamma=\frac{X^2}{2},\\
\sum_{\gamma=0}^{\beta}w_\gamma\,(h\gamma)^2=h^3\Big(\frac{\beta(\beta+1)(2\beta+1)}{6}-\frac{\beta^2}{2}\Big)=\frac{X^3}{3}+\frac{h^2X}{6},
\end{gather*}
and, exactly as in Step~1 of the proof of Lemma~\ref{lem:H1} (with $N$ replaced by $\beta$ and $1$ by $X$),
\[
\sum_{\gamma=0}^{\beta}w_\gamma\,e^{-\sigma h\gamma}=\kappa_0\bigl(1-e^{-\sigma X}\bigr),\qquad
\sum_{\gamma=0}^{\beta}w_\gamma\,e^{\sigma h\gamma}=\kappa_0\bigl(e^{\sigma X}-1\bigr);
\]
the second identity follows from the first by replacing $\sigma$ with $-\sigma$, which changes the sign of $\kappa_0$.
Now we write
\[
g(X-h\gamma)=\frac{1}{2\sigma^4}\Big[\tfrac12e^{\sigma X}e^{-\sigma h\gamma}+\tfrac12e^{-\sigma X}e^{\sigma h\gamma}-1-\frac{\sigma^2}{2}\big(X^2-2X\,h\gamma+(h\gamma)^2\big)\Big]
\]
and sum with the weights $w_\gamma$. The exponential terms give $\frac{\kappa_0}{2}\big[(e^{\sigma X}-1)+(1-e^{-\sigma X})\big]=\kappa_0\sinh\sigma X$, and the polynomial terms give $X^3-X^3+\frac{X^3}{3}+\frac{h^2X}{6}$ inside the parentheses. Hence
\begin{equation}\label{eq:SX}
S(X)=\frac{1}{2\sigma^4}\Big[\kappa_0\sinh\sigma X-X-\frac{\sigma^2}{2}\Big(\frac{X^3}{3}+\frac{h^2X}{6}\Big)\Big],
\qquad 0\le X\le1;
\end{equation}
for $X=0$ both sides vanish. In the same way, using the trapezoidal weights $C_{\gamma,0}$ on $[0,1]$ but keeping $X$ fixed in $g(X-h\gamma)$, we obtain
\[
\begin{aligned}
\sum_{\gamma=0}^{N}C_{\gamma,0}\,g(X-h\gamma)
=\frac{1}{2\sigma^4}\Big[&\frac{\kappa_0}{2}\Big(e^{\sigma X}\bigl(1-e^{-\sigma}\bigr)+e^{-\sigma X}\bigl(e^{\sigma}-1\bigr)\Big)\\
&-1-\frac{\sigma^2}{2}\Big(X^2-X+\frac13+\frac{h^2}{6}\Big)\Big].
\end{aligned}
\]

\emph{Step 4: the term $F_{12}$.}
We substitute~\eqref{eq:SX} and the last formula into~\eqref{eq:F12S}. In the exponential part, $2\kappa_0\sinh\sigma X=\kappa_0\big(e^{\sigma X}-e^{-\sigma X}\big)$, and
\[
\kappa_0\big(e^{\sigma X}-e^{-\sigma X}\big)-\frac{\kappa_0}{2}\Big(e^{\sigma X}\bigl(1-e^{-\sigma}\bigr)+e^{-\sigma X}\bigl(e^{\sigma}-1\bigr)\Big)=\frac{\kappa_0}{2}\,E(X).
\]
Collecting the polynomial terms, we arrive at
\begin{equation}\label{eq:F12}
F_{12}=\frac{1}{2\sigma^4}\Big[\frac{\kappa_0}{2}\,E(X)-\frac{\sigma^2}{3}X^3+\frac{\sigma^2}{2}X^2-\Big(\frac{\sigma^2}{2}+2+\frac{\sigma^2h^2}{6}\Big)X+1+\frac{\sigma^2}{6}+\frac{\sigma^2h^2}{12}\Big].
\end{equation}

\emph{Step 5: the sum $F_{11}+F_{12}$.}
Dividing the polynomial part of~\eqref{eq:F12} by $2\sigma^4$ and adding it to that of~\eqref{eq:F11}, we see that the terms with $X^3$, $X^2$, $\big(\frac1{4\sigma^2}+\frac1{\sigma^4}\big)X$ and the constants $-\frac1{2\sigma^4}-\frac1{12\sigma^2}$ cancel, and only
\[
-\frac{h^2}{12\sigma^2}\,X+\frac{h^2}{24\sigma^2}=R\,h\beta+T
\]
remains. The coefficient of $E(X)$ in the sum is
\begin{align*}
-\frac{1}{4\sigma^5}+\frac{\kappa_0}{4\sigma^4}&=\frac{\sigma\kappa_0-1}{4\sigma^5}
=\frac{1}{4\sigma^5}\Big(\frac{\sigma h(e^{\sigma h}+1)}{2(e^{\sigma h}-1)}-1\Big)\\
&=\frac{\sigma h(e^{\sigma h}+1)-2(e^{\sigma h}-1)}{8\sigma^5(e^{\sigma h}-1)}=M.
\end{align*}
Since
\begin{align*}
M\,E(X)&=M(1+e^{-\sigma})e^{\sigma h\beta}-M(1+e^{\sigma})e^{-\sigma h\beta}\\
&=P\,e^{\sigma h\beta}+Q\,e^{-\sigma h\beta},
\end{align*}
this proves~\eqref{eq:F1}--\eqref{eq:PQRT}.}
\end{proof}

Thus $F_1$ is a linear combination of $1$, $h\beta$, $e^{\sigma h\beta}$ and $e^{-\sigma h\beta}$, all of which are annihilated by $D_2$ (see~\eqref{eq:D2prop}). This observation is the key to Section~\ref{sec:main}.
Note also that\yangi{, by~\eqref{eq:PQRT} and Step~3 of the proof of Lemma~\ref{lem:H1},
\[
M=\frac{1}{8\sigma^5}\Big(\sigma h\coth\frac{\sigma h}{2}-2\Big)=\frac{h^2}{48\sigma^3}+O(h^4)
\]
for fixed $\sigma$}, so $F_1(h\beta)=O(h^2)$ uniformly for $\beta=0,1,\dots,N$. At the endpoints,
\begin{equation}\label{eq:F1ends}
F_1(0)=P+Q+T,\qquad F_1(1)=Pe^\sigma+Qe^{-\sigma}+R+T.
\end{equation}
\section{The Algorithm for Solving the System~\eqref{eq:sys1}--\eqref{eq:sys3}}\label{sec:algorithm}

We now solve the system by Sobolev's method~\cite{Sobolev1974,SobolevVaskevich1997}, using the discrete analogue~\eqref{eq:D2}. Setting $C_{\gamma,1}=0$ for $\gamma<0$ and $\gamma>N$, we can regard the sum in~\eqref{eq:sys1} as a discrete convolution and define
\begin{equation}\label{eq:u2}
u_2(h\beta)=C_{\beta,1}*G_2(h\beta)+\cA+\cB\,e^{-\sigma h\beta},\text{  for}\qquad\beta\in\mathbb{Z}.
\end{equation}
According to~\eqref{eq:sys1}, $u_2(h\beta)=F_1(h\beta)$ for $0\le\beta\le N$. Applying $D_2$ to~\eqref{eq:u2} and using~\eqref{eq:D2prop}, we find
\begin{equation}\label{eq:CDu}
C_{\beta,1}=D_2(h\beta)*u_2(h\beta),\quad\beta\in\mathbb{Z},\qquad\text{in particular}\quad D_2*u_2=0\ \ \text{for}\ \beta<0,\ \beta>N.
\end{equation}
So the problem reduces to finding $u_2(h\beta)$ for $\beta<0$ and $\beta>N$.

Take first $\beta\le0$. Then $\sgn(h\beta-h\gamma)=-1$ for $\gamma>\beta$, and~\eqref{eq:sys2}--\eqref{eq:sys3} give
\begin{gather*}
C_{\beta,1}*G_2(h\beta)=-\kappa\,e^{\sigma h\beta}+\widetilde B\,e^{-\sigma h\beta}-\widetilde A,\\
\kappa=\frac{H_1}{4\sigma^3},\qquad\widetilde B=\frac{1}{4\sigma^3}\sum_{\gamma=0}^{N}C_{\gamma,1}e^{\sigma h\gamma},\qquad\widetilde A=\frac{h}{2\sigma^2}\sum_{\gamma=0}^{N}C_{\gamma,1}\gamma.
\end{gather*}
For $\beta\ge N$ the same computation goes through with the opposite signs. With the notation $B^\mp=\cB\pm\widetilde B$, $A^\mp=\cA\mp\widetilde A$, this yields
\[
u_2(h\beta)=\begin{cases}
-\kappa e^{\sigma h\beta}+B^-e^{-\sigma h\beta}+A^-,&\beta\le0,\\
F_1(h\beta),&0\le\beta\le N,\\
\kappa e^{\sigma h\beta}+B^+e^{-\sigma h\beta}+A^+,&\beta\ge N.
\end{cases}
\]
Matching the pieces at $\beta=0$ and $\beta=N$ removes $A^\mp$, and for $k\ge1$ we get
\begin{equation}\label{eq:U}
\begin{aligned}
u_2(-hk)&=\kappa\big(1-e^{-\sigma hk}\big)+B^-\big(e^{\sigma hk}-1\big)+F_1(0),\\
u_2(h(N+k))&=\kappa e^{\sigma}\big(e^{\sigma hk}-1\big)+B^+e^{-\sigma}\big(e^{-\sigma hk}-1\big)+F_1(1).
\end{aligned}
\end{equation}
Only $B^-$ and $B^+$ are still unknown. They are found from~\eqref{eq:CDu} at $\beta=-1$ and $\beta=N+1$, i.e. from the equations
\[
\sum_{\gamma\in\mathbb Z}D_2(-h-h\gamma)\,u_2(h\gamma)=0,\qquad
\sum_{\gamma\in\mathbb Z}D_2\big(h(N+1)-h\gamma\big)\,u_2(h\gamma)=0 .
\]
To compute these convolutions we need some notation. Let $c=2\sigma^3/p_2$ and $\lambda=\lambda_1$. With the Kronecker symbol $\delta_{i,j}$, formula~\eqref{eq:D2} can be written in the compact form
\begin{equation}\label{eq:D2one}
D_2(hm)=c\big[K_1\delta_{m,0}-q\,\delta_{|m|,1}+A_1\lambda^{|m|-1}\big],\qquad m\in\mathbb{Z},
\end{equation}
where $q=e^{\sigma h}$. Since $\mathcal{P}_2(\lambda)=0$, we have $\lambda+\lambda^{-1}=-p_1/p_2$; together with the identity $\lambda(1+q^2)-q(\lambda^2+1)=(\lambda-q)(1-q\lambda)$, this allows us to rewrite the constants $K_1$ and $A_1$ as
\begin{equation}\label{eq:K1A1}
K_1=(1+q)^2-q\Big(\lambda+\frac1\lambda\Big),\qquad
A_1=\frac{(1-\lambda)(q-\lambda)(1-q\lambda)}{1+\lambda}.
\end{equation}
We also put
\begin{equation}\label{eq:S}
S_+=\frac{\lambda q}{1-\lambda q},\qquad
S_0=\frac{\lambda}{1-\lambda},\qquad
S_-=\frac{\lambda}{q-\lambda},\qquad
S_1=\frac{\lambda}{(1-\lambda)^2}.
\end{equation}
These quantities are well defined for every $\sigma>0$, since $|\lambda|<1<q$. If, in addition, $|\lambda|q<1$, they are the sums of the geometric-type series
\begin{equation}\label{eq:Sser}
S_+=\sum_{k=1}^{\infty}(\lambda q)^k,\qquad S_0=\sum_{k=1}^{\infty}\lambda^k,\qquad
S_-=\sum_{k=1}^{\infty}\Big(\frac\lambda q\Big)^k,\qquad S_1=\sum_{k=1}^{\infty}k\lambda^k
\end{equation}
(for $S_0$, $S_-$ and $S_1$ the condition $|\lambda|<1$ is sufficient).

Now assume $|\lambda_1|e^{\sigma h}<1$. We split each of the two convolutions above into the ranges $\gamma\le-1$, $0\le\gamma\le N$ and $\gamma\ge N+1$. In the middle range $u_2(h\gamma)=F_1(h\gamma)$, and in the outer ranges $u_2$ is given by~\eqref{eq:U}. We insert $D_2$ in the form~\eqref{eq:D2one}, and the resulting series of the form $\sum_k\lambda^k$, $\sum_k(\lambda q)^k$, $\sum_k(\lambda/q)^k$ and $\sum_k k\lambda^k$ are summed by~\eqref{eq:S}--\eqref{eq:Sser}. The result is the system
\begin{equation}\label{eq:Bsys}
a_1B^-+b_1B^+=T_1,\qquad a_2B^-+b_2B^+=T_2,
\end{equation}
in which $q=e^{\sigma h}$, $\lambda=\lambda_1$, and
\begin{align*}
a_1&=K_1(q-1)-q(q^2-1)+\frac{A_1}{\lambda^2}(S_+-S_0),\\
b_1&=A_1\lambda^Ne^{-\sigma}(S_--S_0),\\
T_1&=-K_1\big[\kappa(1-q^{-1})+F_1(0)\big]+q\big[\kappa(1-q^{-2})+2F_1(0)\big]\\
&\quad-\frac{A_1}{\lambda^2}\big[\kappa(S_0-S_-)+F_1(0)S_0\big]\\
&\quad-A_1\Phi^--A_1\lambda^N\big[\kappa e^{\sigma}(S_+-S_0)+F_1(1)S_0\big],\\
a_2&=A_1\lambda^N(S_+-S_0),\\
b_2&=e^{-\sigma}\Big[K_1(q^{-1}-1)+q-q^{-1}+\frac{A_1}{\lambda^2}(S_--S_0)\Big],\\
T_2&=-K_1\big[\kappa e^{\sigma}(q-1)+F_1(1)\big]+q\big[\kappa e^{\sigma}(q^2-1)+2F_1(1)\big]\\
&\quad-\frac{A_1}{\lambda^2}\big[\kappa e^{\sigma}(S_+-S_0)+F_1(1)S_0\big]\\
&\quad-A_1\Phi^+-A_1\lambda^N\big[\kappa(S_0-S_-)+F_1(0)S_0\big].
\end{align*}
The finite sums $\Phi^-=\sum\limits_{\gamma=0}^{N}\lambda^\gamma F_1(h\gamma)$ and
$\Phi^+=\sum\limits_{\gamma=0}^{N}\lambda^{N-\gamma}F_1(h\gamma)$  can be written in closed form with the help of~\eqref{eq:F1}:
\begin{align*}
\Phi^-&=P\,J_N(\lambda q)+Q\,J_N(\lambda/q)+Rh\,L_N+T\,J_N(\lambda),\\
\Phi^+&=Pe^{\sigma}J_N(\lambda/q)+Qe^{-\sigma}J_N(\lambda q)+(R+T)\,J_N(\lambda)-Rh\,L_N,
\end{align*}
where $J_N(z)=\frac{1-z^{N+1}}{1-z}$ and $L_N=\frac{\lambda(1-(N+1)\lambda^N+N\lambda^{N+1})}{(1-\lambda)^2}$. Solving~\eqref{eq:Bsys} by Cramer's rule, we obtain
\[
B^-=\frac{T_1b_2-T_2b_1}{a_1b_2-a_2b_1},\qquad B^+=\frac{a_1T_2-a_2T_1}{a_1b_2-a_2b_1}.
\]
It is worth stressing that, however large $N$ is, only these two unknowns have to be determined.

\section{The Analytical Forms of the Optimal Coefficients}\label{sec:main}

We can now state the main result.

\begin{theorem}\label{thm:main}
Let $\sigma>0$ and $|\lambda_1|e^{\sigma h}<1$. Then the coefficients of the optimal quadrature formula~\eqref{eq:qf} with equally spaced nodes in $\W$ are
\begin{align}
C_{0,1}&=\frac{cA_1}{\lambda_1}\big(W^-+\lambda_1^NW^+\big)-c\,e^{\sigma h}\,w^-,\label{eq:C01}\\
C_{\beta,1}&=\frac{cA_1}{\lambda_1}\big(\lambda_1^{\beta}W^-+\lambda_1^{N-\beta}W^+\big),\qquad\beta=1,2,\dots,N-1,\label{eq:Cb1}\\
C_{N,1}&=\frac{cA_1}{\lambda_1}\big(\lambda_1^NW^-+W^+\big)-c\,e^{\sigma h}\,w^+,\label{eq:CN1}
\end{align}
where $c=2\sigma^3/p_2$,
\begin{align*}
W^-&=(\kappa+P)(S_0-S_-)+(B^--Q)(S_+-S_0)+Rh\,S_1,\\
W^+&=(\kappa-P)e^{\sigma}(S_+-S_0)+(B^+-Q)e^{-\sigma}(S_--S_0)-Rh\,S_1,\\
w^-&=(\kappa+P)(1-e^{-\sigma h})+(B^--Q)(e^{\sigma h}-1)+Rh,\\
w^+&=(\kappa-P)e^{\sigma}(e^{\sigma h}-1)+(B^+-Q)e^{-\sigma}(e^{-\sigma h}-1)-Rh,
\end{align*}
Here $\kappa=H_1/(4\sigma^3)$ with $H_1$ from~\eqref{eq:H1}, the constants $P,Q,R$ are defined in~\eqref{eq:PQRT}, the sums $S_\pm,S_0,S_1$ in~\eqref{eq:S}, and $B^\mp$ is the solution of~\eqref{eq:Bsys}.
\end{theorem}

\begin{proof}
From~\eqref{eq:CDu} and~\eqref{eq:D2one} we have, for $0\le\beta\le N$,
\begin{equation}\label{eq:Cexp}
C_{\beta,1}=c\Big[K_1F_1(h\beta)-e^{\sigma h}\big(u_2(h\beta-h)+u_2(h\beta+h)\big)+\frac{A_1}{\lambda_1}\sum_{\gamma\in\mathbb{Z}}\lambda_1^{|\beta-\gamma|}u_2(h\gamma)\Big].
\end{equation}
The right-hand side of~\eqref{eq:F1} is defined for every $\gamma\in\mathbb{Z}$; we denote this extension by $\widetilde F_1(h\gamma)$ and put $w(h\gamma)=u_2(h\gamma)-\widetilde F_1(h\gamma)$. Clearly $w=0$ for $0\le\gamma\le N$, and~\eqref{eq:U},~\eqref{eq:F1ends} give, for $k\ge1$,
\begin{align*}
w(-hk)&=(\kappa+P)(1-e^{-\sigma hk})+(B^--Q)(e^{\sigma hk}-1)+Rhk,\\
w(h(N+k))&=(\kappa-P)e^{\sigma}(e^{\sigma hk}-1)+(B^+-Q)e^{-\sigma}(e^{-\sigma hk}-1)-Rhk.
\end{align*}
Because $\widetilde F_1$ is a combination of $1$, $h\beta$, $e^{\pm\sigma h\beta}$, Theorem~\ref{thm:D2} gives $D_2*\widetilde F_1\equiv0$, and so $C_{\beta,1}=D_2*w$. Now replace $u_2$ by $w$ in~\eqref{eq:Cexp}. Since $w$ vanishes for $0\le\gamma\le N$, the first term disappears; the second term survives only for $\beta=0$, where it equals $w(-h)=w^-$, and for $\beta=N$, where it equals $w(h(N+1))=w^+$. For the last term we have
\[
\sum_{\gamma\in\mathbb{Z}}\lambda_1^{|\beta-\gamma|}w(h\gamma)=\lambda_1^{\beta}\sum_{k\ge1}\lambda_1^kw(-hk)+\lambda_1^{N-\beta}\sum_{k\ge1}\lambda_1^kw(h(N+k))=\lambda_1^\beta W^-+\lambda_1^{N-\beta}W^+,
\]
where the series are evaluated by~\eqref{eq:S}. This proves~\eqref{eq:C01}--\eqref{eq:CN1}.
\end{proof}

\begin{figure}[!htbp]
\centering
\includegraphics[width=0.6\textwidth]{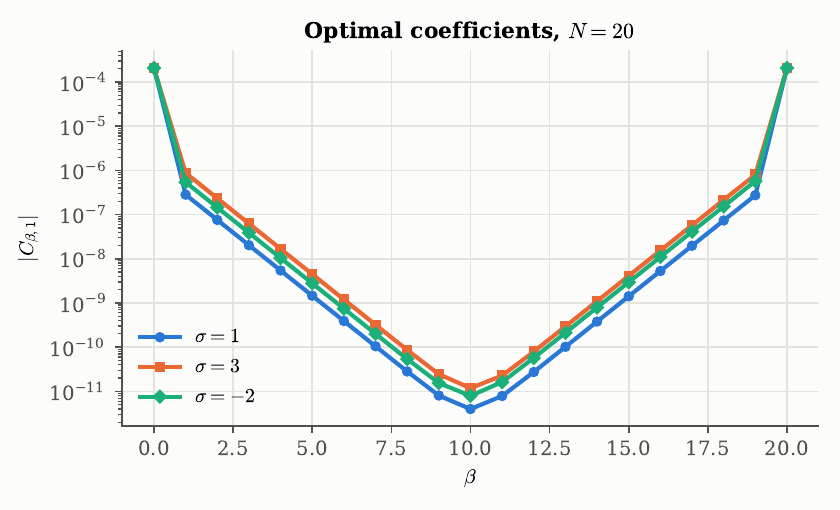}
\caption{Moduli of the optimal coefficients $|C_{\beta,1}|$ for $N=20$ (logarithmic scale). The interior coefficients decrease like $|\lambda_1|^{\min(\beta,N-\beta)}$; for $\sigma=-2$ the profile is the mirror image of that for $\sigma=2$, cf.~\eqref{eq:reflect}.}\label{fig:coeff}
\end{figure}

\begin{remark}\label{rem:decay}
The interior coefficients are obtained from two geometric progressions with ratio $\lambda_1\approx\sqrt3-2\approx-0.268$. They therefore decay exponentially as one moves away from the ends of the interval (Figure~\ref{fig:coeff}), and most of the correction to the trapezoidal rule comes from $C_{0,1}$ and $C_{N,1}$. Computing all $N+1$ coefficients takes $O(N)$ operations, whereas solving the $(N+3)\times(N+3)$ system directly costs $O(N^3)$.
\end{remark}

\begin{remark}
The assumption $|\lambda_1|e^{\sigma h}<1$, which is equivalent to $0<\sigma h<1.42669\ldots$, is needed only to ensure convergence of the series in the proof. In practice formulas~\eqref{eq:C01}--\eqref{eq:CN1} work without it. For instance, for $\sigma=50$ and $N=5$ we have $|\lambda_1|e^{\sigma h}\approx1226$, and still the formulas agree with the direct solution of~\eqref{eq:sys1}--\eqref{eq:sys3} up to a relative deviation of $4.5\cdot10^{-23}$.
\end{remark}

\section{Exactness and Symmetry of the Optimal Quadrature Formula}\label{sec:exact}

\begin{theorem}\label{thm:exact}
For every $N\ge1$, the optimal quadrature formula~\eqref{eq:qf} with the coefficients~\eqref{eq:C0} and~\eqref{eq:C01}--\eqref{eq:CN1} integrates every function $\varphi(x)=a+bx+c\,e^{-\sigma x}$, $a,b,c\in\mathbb{R}$, exactly.
\end{theorem}
\begin{proof}
The coefficients of Theorem~\ref{thm:main} solve system~\eqref{eq:sys1}--\eqref{eq:sys3}; in particular they satisfy~\eqref{eq:sys2}--\eqref{eq:sys3}, which are the same as~\eqref{eq:cond1}--\eqref{eq:cond2}. We saw in Section~\ref{sec:problem} that~\eqref{eq:cond1} means $(\ell,x)=0$ and~\eqref{eq:cond2} means $(\ell,e^{-\sigma x})=0$, while $(\ell,1)=0$ holds for the trapezoidal weights~\eqref{eq:C0}. The claim now follows from the linearity of $\ell$.
\end{proof}

The case $\sigma<0$ does not require a separate analysis, as the next proposition shows.

\begin{proposition}\label{prop:reflect}
Let $C_{\beta,1}(\sigma)$ denote the optimal coefficients in the space with parameter $\sigma$. Then
\begin{equation}\label{eq:reflect}
C_{\beta,1}(-\sigma)=-C_{N-\beta,1}(\sigma),\qquad\beta=0,1,\dots,N,
\end{equation}
and the optimal error functionals for $\sigma$ and $-\sigma$ have the same norm.
\end{proposition}
\begin{proof}
For $\varphi$ in the space with parameter $\sigma$ put $\tilde\varphi(x)=\varphi(1-x)$. Then $\tilde\varphi'''(x)+(-\sigma)\tilde\varphi''(x)=-\big(\varphi'''+\sigma\varphi''\big)(1-x)$, so $\varphi\mapsto\tilde\varphi$ is an isometry from the space with parameter $\sigma$ onto the space with parameter $-\sigma$. Let $\ell$ be the error functional with coefficients $C_{\beta,1}$ in the space with parameter $-\sigma$. Using $C_{\beta,0}=C_{N-\beta,0}$ and $\int_0^1\tilde\varphi=\int_0^1\varphi$, we get
\[
(\ell,\tilde\varphi)=\int_0^1\varphi\,dx-\sum_{\beta}C_{\beta,0}\varphi(h\beta)-\sum_\beta\big(-C_{N-\beta,1}\big)\varphi'(h\beta),
\]
and this is the error of the formula with coefficients $-C_{N-\beta,1}$ in the space with parameter $\sigma$. Thus the map $C_{\beta,1}\mapsto-C_{N-\beta,1}$ keeps the norm of the error functional and the constraints~\eqref{eq:cond1}--\eqref{eq:cond2} unchanged, and it takes the minimizer to the minimizer.
\end{proof}

\begin{corollary}
If $\sigma<0$, the optimal formula is exact for $1$, $x$ and the growing exponential $e^{|\sigma|x}$, and its coefficients are obtained from Theorem~\ref{thm:main} via~\eqref{eq:reflect}. We also observed that formulas~\eqref{eq:C01}--\eqref{eq:CN1}, with $\lambda_1$ taken as the root of $\mathcal P_2$ satisfying $|\lambda_1|<1$, give the same values when applied directly with $\sigma<0$.
\end{corollary}

\section{Discussion and Numerical Results}\label{sec:numerics}

All computations were done in Python with the \texttt{mpmath} library, using $40$ significant digits. The code that produces all tables and figures of this section, and an independent check of the formulas of Sections~\ref{sec:norm}--\ref{sec:exact}, is openly available~\cite{Repo}; it was written with the help of an AI assistant (see the Declarations), and every result was checked by the authors. For small $|\sigma|$ the precision is raised automatically, because~\eqref{eq:G3}--\eqref{eq:Phi} involve cancellations of order $\sigma^{-7}$. Exact integrals were obtained symbolically with \texttt{sympy} or by tanh--sinh quadrature with $40$ digits. In what follows, $R_N(\varphi)=\int_0^1\varphi\,dx-Q_N(\varphi)$ denotes the error of a rule $Q_N$ with step $h=1/N$.

For comparison we use the following classical rules: the composite Simpson rule and the Euler--Maclaurin formula with one correction term, both on the same $N+1$ equally spaced nodes as the optimal formula; the composite two-point Gauss--Legendre rule with $N/2$ panels (``Gauss-2'', $N$ function evaluations); and the composite Boole rule on the same $N+1$ nodes ($N$ divisible by $4$), which has order six~\cite{DavisRabinowitz1984}. These rules use different data: the Simpson, Gauss and Boole rules use function values only, the Euler--Maclaurin rule uses in addition $\varphi'$ at the two end points, and the optimal formula uses $\varphi'$ at all nodes. The comparisons below are therefore comparisons of accuracy for a given $N$, not of computational cost.

\subsection{Verification of the formulas}

Table~\ref{tab:coeff} shows the optimal coefficients for $\sigma=1$, $N=10$, computed from Theorem~\ref{thm:main}, and their difference from the direct LU solution of~\eqref{eq:sys1}--\eqref{eq:sys3}. The two agree to working precision. Here $\lambda_1=-0.267794591734\ldots$ and $H_1=5.266793587\cdot10^{-4}$, and conditions~\eqref{eq:sys2}--\eqref{eq:sys3} hold with an error below $10^{-44}$. We repeated the comparison for $\sigma\in\{\pm0.01,\pm0.5,\pm1,\pm2,\pm5,\pm10,50\}$ and $N\in\{5,10,20\}$; the relative deviation never exceeded $5\cdot10^{-23}$. Separately, we checked the properties~\eqref{eq:D2prop}, the value of $H_1$, and formula~\eqref{eq:F1} against definition~\eqref{eq:F1def} evaluated by numerical integration; in every case the deviation was below $10^{-36}$.

\begin{table}[!htbp]
\centering
\caption{Optimal coefficients $C_{\beta,1}$ for $\sigma=1$, $N=10$ and their deviation from the direct solution of system~\eqref{eq:sys1}--\eqref{eq:sys3}.}\label{tab:coeff}
\begin{tabular}{rcc}
\toprule
$\beta$ & $C_{\beta,1}$ (Theorem~\ref{thm:main}) & deviation \\
\midrule
0 & $8.315206157146442\cdot 10^{-4}$ & $2.1\cdot 10^{-47}$ \\
1 & $2.298195603544574\cdot 10^{-6}$ & $4.0\cdot 10^{-47}$ \\
2 & $-6.156432384321333\cdot 10^{-7}$ & $4.4\cdot 10^{-48}$ \\
3 & $1.656086073347098\cdot 10^{-7}$ & $8.4\cdot 10^{-47}$ \\
4 & $-4.712240023262307\cdot 10^{-8}$ & $1.6\cdot 10^{-46}$ \\
5 & $2.297523615157617\cdot 10^{-8}$ & $2.0\cdot 10^{-46}$ \\
6 & $-4.482449375156131\cdot 10^{-8}$ & $7.7\cdot 10^{-47}$ \\
7 & $1.564123857069612\cdot 10^{-7}$ & $8.9\cdot 10^{-47}$ \\
8 & $-5.811378663970065\cdot 10^{-7}$ & $6.4\cdot 10^{-47}$ \\
9 & $2.169301327931405\cdot 10^{-6}$ & $5.0\cdot 10^{-47}$ \\
10 & $-8.350443808765001\cdot 10^{-4}$ & $4.3\cdot 10^{-47}$ \\
\bottomrule
\end{tabular}
\end{table}

\subsection{Exactness of the quadrature formula}

By construction, the formula is exact for $1$, $x$ and $e^{-\sigma x}$ (Theorem~\ref{thm:exact}). We checked this for $\sigma\in\{-2,0.5,1,3,10\}$ and $N\in\{1,4,16\}$ on the functions $1$, $x$, $e^{-\sigma x}$ and $3-2x+5e^{-\sigma x}$: in all cases the error did not exceed $10^{-39}$, i.e.\ it was at the level of the working precision. For comparison, for $e^{-10x}$ and $N=16$ the Simpson and Euler--Maclaurin rules give the errors $8.1\cdot10^{-5}$ and $2.1\cdot10^{-5}$. The exactness concerns only the exponent of the formula itself: when $e^{-\tau x}$ with $\tau\neq\sigma$, $\tau\neq0$, is integrated by the formula with a fixed $\sigma$, the error is of order $h^4$.

\subsection{Norm of the error functional and the order of convergence}\label{sec:normorder}

Table~\ref{tab:norm} lists the norm $\|\ell\|_{\Ws}$ of the optimal formula, computed by~\eqref{eq:norm2}, together with the observed order $p=\log_2(\|\ell\|_N/\|\ell\|_{2N})$, which approaches $3$, and the quantity $\sqrt{30240}\,N^3\|\ell\|$, which approaches $1$. As a reference we take the simplest admissible formula that uses derivatives only at the end points: $C_{0,1}=-C_{N,1}=H_1/(1-e^{-\sigma})$ and $C_{\beta,1}=0$ for $1\le\beta\le N-1$. It satisfies~\eqref{eq:cond1}--\eqref{eq:cond2}, and by Lemma~\ref{lem:H1} its end weights equal $h^2/12+O(h^4)$, so it can be viewed as an Euler--Maclaurin-type formula admissible in $\W$; its error functional is denoted by $\ell_{\mathrm{EM},\sigma}$. The ratio $\|\ell_{\mathrm{EM},\sigma}\|/\|\ell\|$ is never smaller than $1$, as it must be (for $N=1$ the two formulas coincide). We also perturbed the optimal solution by $\varepsilon$ in a random direction compatible with~\eqref{eq:cond1}--\eqref{eq:cond2} and observed that $\|\ell\|^2$ grows like $\varepsilon^2$.

\begin{table}[!htbp]
\centering
\caption{Norm of the error functional of the optimal formula, the observed order and the comparison with the admissible Euler--Maclaurin-type formula.}\label{tab:norm}
\begin{tabular}{cccccc}
\toprule
$\sigma$ & $N$ & $\|\ell\|_{\Ws}$ & $p$ & $\sqrt{30240}\,N^3\|\ell\|$ & $\|\ell_{\mathrm{EM},\sigma}\|/\|\ell\|$\\
\midrule
$1$ & 4 & $8.9806\cdot 10^{-5}$ & -- & 0.9994801 & 1.001558 \\
 & 8 & $1.123\cdot 10^{-5}$ & 2.9995 & 0.9998376 & 1.000423 \\
 & 16 & $1.4039\cdot 10^{-6}$ & 2.9998 & 0.9999553 & 1.00011 \\
 & 32 & $1.7549\cdot 10^{-7}$ & 3.0000 & 0.9999883 & 1.000028 \\
 & 64 & $2.1937\cdot 10^{-8}$ & 3.0000 & 0.999997 & 1.000007 \\
 & 128 & $2.7421\cdot 10^{-9}$ & 3.0000 & 0.9999992 & 1.000002 \\
\midrule
$3$ & 4 & $8.9437\cdot 10^{-5}$ & -- & 0.9953833 & 1.013682 \\
 & 8 & $1.1215\cdot 10^{-5}$ & 2.9954 & 0.9985427 & 1.003783 \\
 & 16 & $1.4034\cdot 10^{-6}$ & 2.9985 & 0.9995978 & 1.000987 \\
 & 32 & $1.7547\cdot 10^{-7}$ & 2.9996 & 0.9998948 & 1.000252 \\
 & 64 & $2.1936\cdot 10^{-8}$ & 2.9999 & 0.9999731 & 1.000064 \\
 & 128 & $2.7421\cdot 10^{-9}$ & 3.0000 & 0.9999932 & 1.000016 \\
\bottomrule
\end{tabular}
\end{table}

These computations lead us to the following conjecture.
\begin{conjecture}\label{conj:norm}
As $h\to0$,
\begin{equation}\label{eq:normasymp}
\|\mathring\ell\|^2_{\Ws}=\frac{|B_6|}{6!}\,h^6\big(1+o(1)\big)=\frac{h^6}{30240}\big(1+o(1)\big),
\end{equation}
where $B_6=1/42$ is a Bernoulli number, and
\begin{equation}\label{eq:Casymp}
C_{0,1}=\frac{h^2}{12}-\frac{\sigma(3-\sqrt3)}{720}h^3+O(h^4),\qquad
C_{N,1}=-\frac{h^2}{12}-\frac{\sigma(3-\sqrt3)}{720}h^3+O(h^4).
\end{equation}
\end{conjecture}
The $h^3$ coefficient in~\eqref{eq:Casymp} was recovered to ten digits by Richardson extrapolation from $N=128,256,512$ for $\sigma=0.5,1,2$. The leading terms are exactly the Euler--Maclaurin weights, and the factor $\sqrt3=\lim_{h\to0}(\lambda_1+2)$ in the next term points to the operator $D_2$ as its source. For $N=8$ and $\sigma=10^{-1},10^{-2},10^{-3}$ we found $12C_{0,1}/h^2=0.99973$, $0.999974$, $0.9999974$, while the largest interior coefficient in absolute value was $4.4\cdot10^{-7}$, $4.4\cdot10^{-8}$, $4.4\cdot10^{-9}$, respectively. In other words, the optimal formula approaches the Euler--Maclaurin formula as $\sigma\to0$. This is what one would expect: the norm~\eqref{eq:normdef} then tends to $\int_0^1(\varphi''')^2dx$, and in the corresponding space the Euler--Maclaurin formula with the first derivative is optimal~\cite{Zhensykbaev1982,ShadimetovHayotovNuraliev2016}.

\subsection{The leading error term and the choice of $\sigma$}

It is well known that the error of the Euler--Maclaurin formula has the leading term $\frac{h^4}{720}[\varphi''']_0^1$~\cite{DavisRabinowitz1984}. Our computations indicate that for the optimal formula the same expression holds with $\frac{d^3}{dx^3}$ replaced by the operator $\frac{d^3}{dx^3}+\sigma\frac{d^2}{dx^2}$ that defines the norm~\eqref{eq:normdef}.

\begin{conjecture}\label{conj:leading}
For $\varphi\in C^6[0,1]$ and fixed $\sigma\neq0$,
\begin{equation}\label{eq:leading}
R_N(\varphi)=\frac{h^4}{720}\Big[\big(\varphi'''+\sigma\varphi''\big)(1)-\big(\varphi'''+\sigma\varphi''\big)(0)\Big]+o(h^4),\qquad h\to0.
\end{equation}
\end{conjecture}

\begin{figure}[!htbp]
\centering
\includegraphics[width=0.72\textwidth]{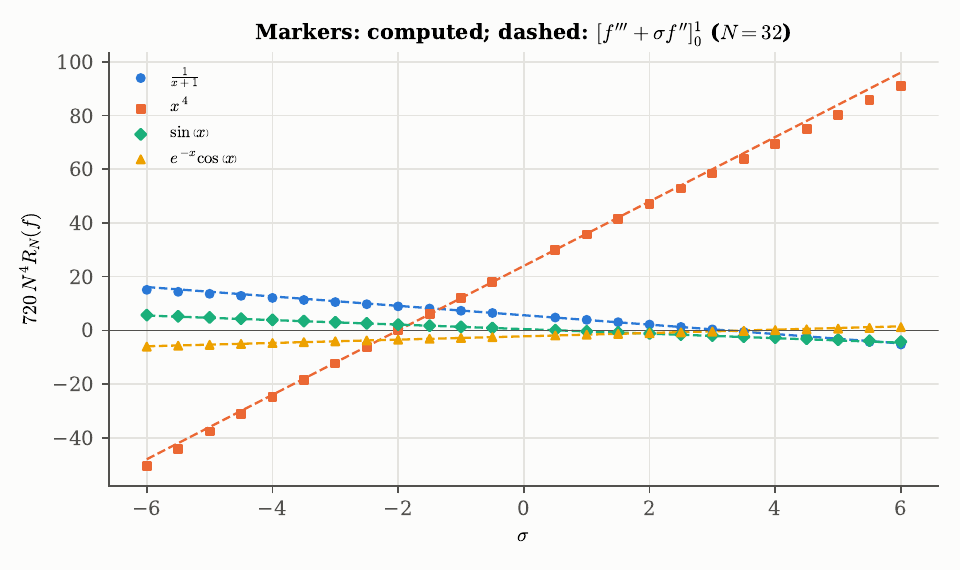}
\caption{The quantity $720N^4R_N(\varphi)$ as a function of $\sigma$ for $N=32$ (markers) and the prediction $\big[\varphi'''+\sigma\varphi''\big]_0^1$ of Conjecture~\ref{conj:leading} (dashed lines). The zeros of the lines are the values $\sigma^*$ from~\eqref{eq:sigmastar}.}\label{fig:leading}
\end{figure}

Table~\ref{tab:leading} lists, for $N=64$, the ratio of the computed error to the right-hand side of~\eqref{eq:leading}. The ratio is close to $1$ for all functions and all values of $\sigma$ we tried. The only visible deviations occur when $\sigma$ is close to $\sigma^*$ (defined below): there the leading term is itself small, and the next term of the expansion shows up ($\sin x$ with $\sigma=0.5$, $\sqrt{1+x}$ with $\sigma=2$). Figure~\ref{fig:leading} confirms that $720N^4R_N(\varphi)$ depends linearly on $\sigma$, as~\eqref{eq:leading} predicts. For $\varphi=e^{-\alpha x}$ we have $\varphi'''+\alpha\varphi''\equiv0$, which agrees with Theorem~\ref{thm:exact}. Formula~\eqref{eq:leading} also tells us how to choose $\sigma$ in practice: the leading term disappears for
\begin{equation}\label{eq:sigmastar}
\sigma^*=-\frac{\varphi'''(1)-\varphi'''(0)}{\varphi''(1)-\varphi''(0)}\qquad\big(\varphi''(1)\neq\varphi''(0)\big).
\end{equation}
For example, $\sigma^*=k\tan\frac k2$ for $\varphi=\sin kx$ and $\sigma^*=-k\cot\frac k2$ for $\varphi=\cos kx$.

\begin{table}[!htbp]
\centering
\caption{Ratio $R_N(\varphi)\big/\frac{h^4}{720}\big[\varphi'''+\sigma\varphi''\big]_0^1$ for $N=64$, and the parameter $\sigma^*$ from~\eqref{eq:sigmastar}.}\label{tab:leading}
\begin{tabular}{lcccccc}
\toprule
$\varphi(x)$ & $[\varphi'']_0^1$ & $[\varphi''']_0^1$ & $\sigma=0.5$ & $\sigma=1$ & $\sigma=2$ & $\sigma^*$\\
\midrule
$x^{4}$ & $12$ & $24$ & 0.9977 & 0.9955 & 0.9910 & $-2$ \\
$\frac{1}{x + 1}$ & $-1.75$ & $5.625$ & 1.0024 & 1.0046 & 1.0077 & $3.214$ \\
$\sqrt{x + 1}$ & $0.1616$ & $-0.3087$ & 1.0026 & 1.0031 & 1.1472 & $1.91$ \\
$\log{\left(x + 1 \right)}$ & $0.75$ & $-1.75$ & 1.0026 & 1.0044 & 0.9906 & $2.333$ \\
$\sin{\left(x \right)}$ & $-0.8415$ & $0.4597$ & 1.1136 & 0.9719 & 0.9763 & $0.5463$ \\
$e^{- x} \cos{\left(x \right)}$ & $0.6191$ & $-2.222$ & 1.0025 & 1.0068 & 1.0278 & $3.588$ \\
$J_{0}\left(5 x\right)$ & $15.3$ & $-42.11$ & 0.9971 & 0.9915 & 0.9524 & $2.752$ \\
\bottomrule
\end{tabular}
\end{table}

Rule~\eqref{eq:sigmastar} requires $\varphi''$ and $\varphi'''$ at the end points. When they are not available, $\sigma$ can be determined from the data that the formula uses anyway. Let $N$ be even. The nodes of the grid with $N/2$ subintervals are among the nodes of the grid with $N$ subintervals, so both $Q_{N/2}(\sigma)$ and $Q_N(\sigma)$ can be computed from the same values $\varphi(h\beta)$, $\varphi'(h\beta)$, $\beta=0,1,\dots,N$. If~\eqref{eq:leading} holds, then
\[
Q_N(\sigma)-Q_{N/2}(\sigma)=R_{N/2}(\varphi)-R_N(\varphi)=\frac{15\,h^4}{720}\big[\varphi'''+\sigma\varphi''\big]_0^1+o(h^4),
\]
which is, to leading order, a linear function of $\sigma$ vanishing at $\sigma^*$. We therefore define
\begin{equation}\label{eq:sigmaR}
\sigma_R=\sigma_R(N)\ \ \text{as the root of the equation}\ \ Q_N(\sigma)-Q_{N/2}(\sigma)=0 ,
\end{equation}
and compute it by the secant method; a few iterations suffice, and each of them costs $O(N)$ operations by Theorem~\ref{thm:main}. The three values --- $\sigma^*$, $\sigma_R(N)$ and the value of $\sigma$ for which the true error $R_N(\varphi)$ vanishes --- are in general different for finite $N$; Table~\ref{tab:sigmaR} shows that $\sigma_R(N)$ approaches $\sigma^*$ as $N$ grows. In the same table we give the observed order $p=\log_2\big(|R_{64}|/|R_{128}|\big)$ of the optimal formula with $\sigma=\sigma_R(N)$ and of the Euler--Maclaurin formula: cancelling the leading term raises the observed order from four to five (for $x^6$ the observed order is even six, because for this function $\varphi'''+\sigma^*\varphi''$ vanishes at both end points; in general, e.g.\ for $x^4+x^2$, the order is five; for $x^{7/2}$ the order is limited by the smoothness).

\begin{table}[!htbp]
\centering
\caption{The parameter $\sigma_R(N)$ defined by~\eqref{eq:sigmaR}, its limit $\sigma^*$ from~\eqref{eq:sigmastar}, and the observed orders $p$ (from $N=64$ and $N=128$) of the optimal formula with $\sigma=\sigma_R(N)$ and of the Euler--Maclaurin formula.}\label{tab:sigmaR}
\begin{tabular}{lccccccc}
\toprule
$\varphi(x)$ & $\sigma^*$ & $\sigma_R(16)$ & $\sigma_R(32)$ & $\sigma_R(64)$ & $\sigma_R(128)$ & $p$ (optimal) & $p$ (E--M)\\
\midrule
$x^6$ & $-4$ & $-4.0203$ & $-4.0045$ & $-4.0011$ & $-4.0003$ & 6.08 & 4.00 \\
$1/(1+x)$ & $3.214$ & $3.1492$ & $3.1836$ & $3.1993$ & $3.2069$ & 5.04 & 4.00 \\
$\sqrt{1+x}$ & $1.91$ & $1.8294$ & $1.8678$ & $1.8883$ & $1.8991$ & 4.98 & 4.00 \\
$\ln(1+x)$ & $2.333$ & $2.2600$ & $2.2959$ & $2.3144$ & $2.3238$ & 5.00 & 4.00 \\
$x^{7/2}$ & $-1.5$ & $-1.3834$ & $-1.4123$ & $-1.4361$ & $-1.4541$ & 4.46 & 3.99 \\
\bottomrule
\end{tabular}
\end{table}

\subsection{Comparison with classical rules}\label{sec:compare}

\begin{figure}[!htbp]
\centering
\includegraphics[width=\textwidth]{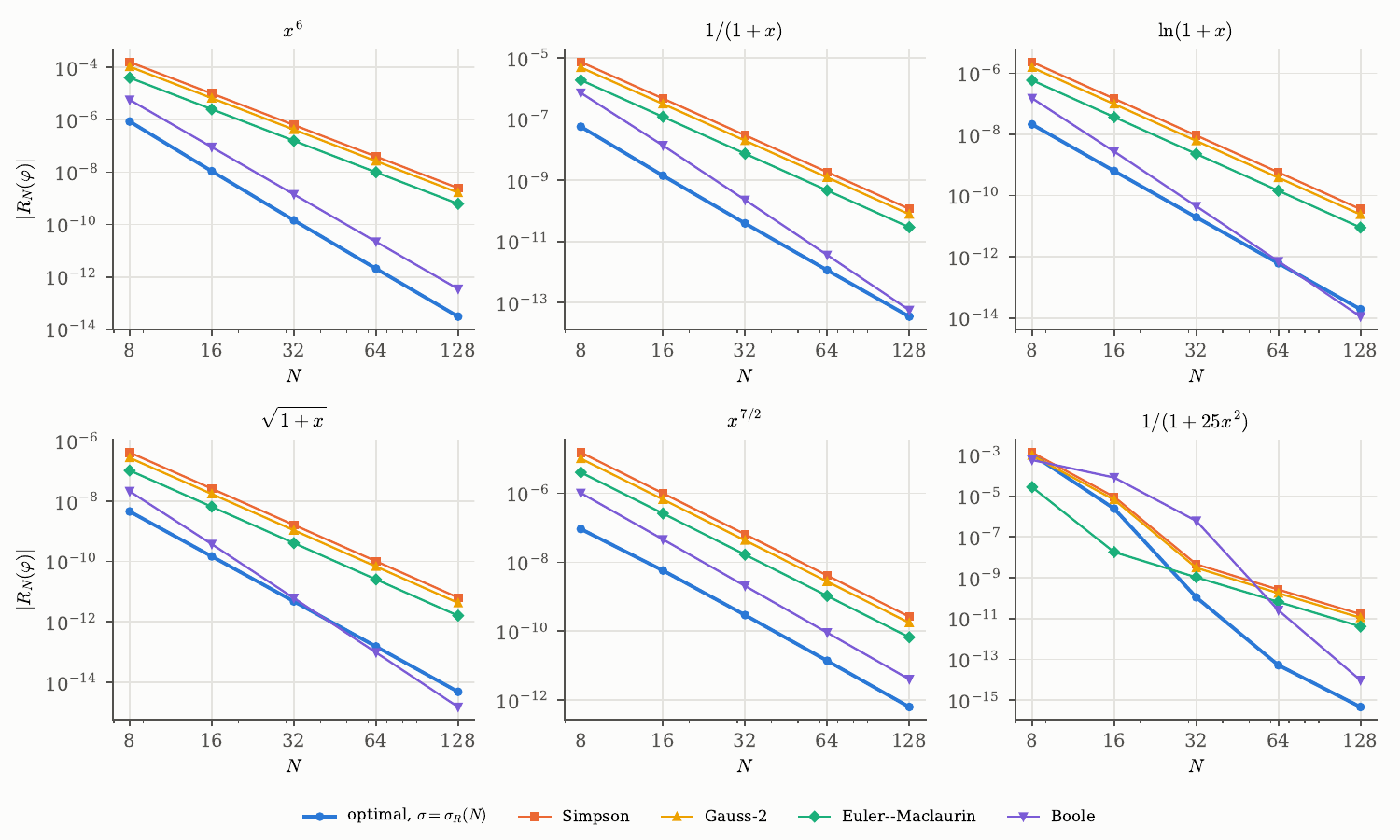}
\caption{Errors $|R_N(\varphi)|$ versus $N$ for the optimal formula with $\sigma=\sigma_R(N)$ and for the classical rules, for integrands of non-exponential type.}\label{fig:conv}
\end{figure}

By construction, the optimal formula is exact for $e^{-\sigma x}$, and it is naturally very accurate for integrands with an exponential or trigonometric component; a comparison on such integrands would only confirm what the formula was designed for. A more demanding test is to compare it with the classical rules on functions for which those rules are known to work well: polynomials, rational, algebraic and logarithmic functions. This is done in Table~\ref{tab:classic} for $N=32$. The optimal formula is used with $\sigma=\sigma_R(N)$ from~\eqref{eq:sigmaR}, that is, no information beyond the values $\varphi(h\beta)$ and $\varphi'(h\beta)$ is used. The smallest error in each row is set in bold. The last three columns show how many times the Euler--Maclaurin (E--M) error exceeds that of the optimal formula for $N=16$, $32$ and $64$. Figure~\ref{fig:conv} shows the convergence for six of these functions.

\begin{sidewaystable}
\centering
\caption{Errors $|R_{32}(\varphi)|$ for integrands of non-exponential type, and the ratio of the Euler--Maclaurin error to the error of the optimal formula for $N=16,32,64$. The optimal formula uses $\sigma=\sigma_R(N)$ from~\eqref{eq:sigmaR}; $\sigma_R(32)$ is shown in the second column.}\label{tab:classic}
\begin{tabular}{lcccccc|ccc}
\toprule
 & & \multicolumn{5}{c|}{$|R_{32}(\varphi)|$} & \multicolumn{3}{c}{E--M / Optimal}\\
$\varphi(x)$ & $\sigma_R(32)$ & Optimal & Simpson & Gauss-2 & E--M & Boole & $N=16$ & $N=32$ & $N=64$\\
\midrule
$x^4$ & $-2.001$ & $1.06\cdot 10^{-11}$ & $1.27\cdot 10^{-7}$ & $8.48\cdot 10^{-8}$ & $3.18\cdot 10^{-8}$ & \textbf{exact} & 669 & 2990 & 12700 \\
$x^6$ & $-4.005$ & $\mathbf{1.46\cdot 10^{-10}}$ & $6.35\cdot 10^{-7}$ & $4.24\cdot 10^{-7}$ & $1.59\cdot 10^{-7}$ & $1.42\cdot 10^{-9}$ & 233 & 1090 & 4800 \\
$1/(1+x)$ & $3.184$ & $\mathbf{3.91\cdot 10^{-11}}$ & $2.97\cdot 10^{-8}$ & $1.98\cdot 10^{-8}$ & $7.45\cdot 10^{-9}$ & $2.28\cdot 10^{-10}$ & 83.8 & 191 & 404 \\
$1/(1+x)^2$ & $4.107$ & $\mathbf{1.14\cdot 10^{-10}}$ & $1.23\cdot 10^{-7}$ & $8.18\cdot 10^{-8}$ & $3.08\cdot 10^{-8}$ & $1.37\cdot 10^{-9}$ & 101 & 269 & 630 \\
$\sqrt{1+x}$ & $1.868$ & $\mathbf{4.76\cdot 10^{-12}}$ & $1.63\cdot 10^{-9}$ & $1.09\cdot 10^{-9}$ & $4.09\cdot 10^{-10}$ & $6.1\cdot 10^{-12}$ & 44.2 & 85.9 & 168 \\
$(1+x)^{3/2}$ & $1.032$ & $1.08\cdot 10^{-11}$ & $1.28\cdot 10^{-9}$ & $8.56\cdot 10^{-10}$ & $3.21\cdot 10^{-10}$ & $\mathbf{2.51\cdot 10^{-12}}$ & 16.9 & 29.7 & 55.1 \\
$\ln(1+x)$ & $2.296$ & $\mathbf{1.97\cdot 10^{-11}}$ & $9.26\cdot 10^{-9}$ & $6.17\cdot 10^{-9}$ & $2.32\cdot 10^{-9}$ & $4.51\cdot 10^{-11}$ & 58 & 118 & 235 \\
$x\ln(1+x)$ & $1.945$ & $\mathbf{4.79\cdot 10^{-11}}$ & $1.32\cdot 10^{-8}$ & $8.82\cdot 10^{-9}$ & $3.31\cdot 10^{-9}$ & $5.61\cdot 10^{-11}$ & 36 & 69.1 & 134 \\
$\arctan x$ & $6.04$ & $3.6\cdot 10^{-10}$ & $1.33\cdot 10^{-8}$ & $8.84\cdot 10^{-9}$ & $3.31\cdot 10^{-9}$ & $\mathbf{5.39\cdot 10^{-11}}$ & 2.07 & 9.21 & 22.3 \\
$\tan x$ & $-5.139$ & $\mathbf{2.22\cdot 10^{-12}}$ & $2.88\cdot 10^{-7}$ & $1.92\cdot 10^{-7}$ & $7.24\cdot 10^{-8}$ & $6.39\cdot 10^{-9}$ & 125 & 32600 & 1050 \\
$x^{7/2}$ & $-1.412$ & $\mathbf{2.93\cdot 10^{-10}}$ & $6.49\cdot 10^{-8}$ & $4.32\cdot 10^{-8}$ & $1.66\cdot 10^{-8}$ & $2.05\cdot 10^{-9}$ & 45.3 & 56.9 & 76.5 \\
$1/(1+25x^2)$ & $0.01734$ & $\mathbf{1.09\cdot 10^{-10}}$ & $4.55\cdot 10^{-9}$ & $3.05\cdot 10^{-9}$ & $1.04\cdot 10^{-9}$ & $6.01\cdot 10^{-7}$ & 0.00742 & 9.56 & 1260 \\
\bottomrule
\end{tabular}
\end{sidewaystable}

From these results we draw the following conclusions.
\begin{enumerate}[label=(\alph*),leftmargin=*]
\item \emph{Fourth-order rules.} For all twelve functions of Table~\ref{tab:classic} the optimal formula with $\sigma=\sigma_R$ is more accurate than the Simpson, Gauss-2 and Euler--Maclaurin rules already at $N=32$. At this $N$ its error is $37$ to $10^4$ times smaller than that of Simpson's rule, $25$ to $8\cdot10^3$ times smaller than that of the Gauss-2 rule, and $9$ to $3\cdot10^3$ times smaller than that of the Euler--Maclaurin formula, which is itself the most accurate of these three rules. (For $\tan x$ the ratio at $N=32$ is even larger, $3.3\cdot10^4$, but this is partly accidental, because the error of the optimal formula changes sign near this $N$.)
\item \emph{Growth of the advantage.} With $\sigma=\sigma_R(N)$ the observed order of the optimal formula is five, against four for the Simpson, Gauss-2 and Euler--Maclaurin rules (Table~\ref{tab:sigmaR}). Accordingly, the ratio E--M/Optimal grows by a factor of about two (about four for polynomials) each time $N$ is doubled (last three columns of Table~\ref{tab:classic}), and the advantage grows with $N$. For the Runge function $1/(1+25x^2)$ the asymptotic regime begins only at $N\approx32$, which is typical of all rules for this function; from then on the optimal formula is the most accurate (Figure~\ref{fig:conv}).
\item \emph{Sixth-order rules.} Boole's rule has order six. At $N=32$ the optimal formula is more accurate than Boole's rule in nine of the twelve rows of Table~\ref{tab:classic}; Boole's rule is exact for $x^4$ and is better for $(1+x)^{3/2}$ and $\arctan x$, and for smooth integrands it overtakes the optimal formula as $N$ grows. Likewise, the Euler--Maclaurin formula with two correction terms, which uses $\varphi'''$ at the end points, has order six. Thus the gain of the optimal formula is a gain over rules of the same order, and it is obtained without derivatives of order higher than one.
\item \emph{Limitations.} If $[\varphi''']_0^1=0$, the Euler--Maclaurin formula is itself of order six. For $1/(1+x^2)$, for example, $\sigma^*=0$, $\sigma_R(N)\to0$, the optimal formula approaches the Euler--Maclaurin formula (cf.\ Section~\ref{sec:normorder}), and its error at $N=32$ is about three times larger than the Euler--Maclaurin error. For cubic polynomials the Simpson, Gauss-2 and Euler--Maclaurin rules are exact, while the optimal formula with a fixed $\sigma\neq0$ has an error of order $h^4$. If $[\varphi'']_0^1=0$, as for $x^2(1-x)^2$, the $h^4$ term in~\eqref{eq:leading} does not depend on $\sigma$ and cannot be cancelled by the choice of $\sigma$.
\end{enumerate}

\section{Conclusion}\label{sec:conclusion}

We have constructed an optimal quadrature formula with derivative in the Hilbert space $\W$, in which the trapezoidal rule is corrected in an optimal way by values of the first derivative. The squared norm of the error functional was written without integrals, and its minimization was reduced to a linear system that, as we proved, has a unique solution. With the Sobolev method and the discrete analogue of $\frac{d^4}{dx^4}-\sigma^2\frac{d^2}{dx^2}$, whose value at $|\beta|=1$ we corrected and proved, this system was solved explicitly; the resulting formulas give all coefficients in $O(N)$ operations. The formula is exact for $1$, $x$ and $e^{-\sigma x}$, and the cases $\sigma$ and $-\sigma$ are mirror images of each other.

\yangi{The numerical experiments agree with the analytical formulas to working precision. They suggest that $\|\ell\|^2\sim h^6/30240$, that the formula turns into the Euler--Maclaurin formula as $\sigma\to0$, and that the leading error term is $\frac{h^4}{720}[\varphi'''+\sigma\varphi'']_0^1$; these statements are formulated as conjectures. If $\sigma$ is chosen as the root of $Q_N(\sigma)-Q_{N/2}(\sigma)=0$, which requires no data other than the values of the integrand and of its first derivative at the nodes, the observed order becomes five. For polynomial, rational, algebraic and logarithmic integrands the formula is then one to four orders of magnitude more accurate than the Simpson, two-point Gauss and Euler--Maclaurin rules, and for moderate $N$ it is in most cases more accurate than the sixth-order Boole rule.}

Several questions remain open. Conjectures~\ref{conj:norm} and~\ref{conj:leading} still need rigorous proofs. It would also be natural to extend the results to the spaces $W_2^{(m,m-1)}$ with $m\ge4$ and to formulas with higher derivatives, and to apply the approach to weighted, Fourier-type and singular integrals.

\backmatter

\bmhead{Acknowledgements}
The authors are grateful to the reviewers for their comments and remarks. In preparing this work, the authors used Claude (Anthropic), a large language model, as an assistant: for help with the derivation and the symbolic and numerical verification of the calculations, for writing the Python code of the numerical experiments, and for translation, language editing and \LaTeX{} typesetting of the manuscript. The authors checked all mathematical statements, proofs, code and numerical results and take full responsibility for the content of the paper.

\section*{Declarations}

\begin{itemize}
\item \textbf{Funding.} The authors received no specific funding for this work.
\item \textbf{Competing interests.} The authors declare no competing interests.
\item \textbf{Ethics approval and consent to participate.} Not applicable.
\item \textbf{Consent for publication.} Not applicable.
\item \textbf{Data availability.} No external data sets were used. All data reported in the tables and figures were generated by the code described below; the generated files are included in the repository~\cite{Repo}.
\item \textbf{Materials availability.} Not applicable.
\item \textbf{Code availability.} The Python code that produces all tables and figures of Section~\ref{sec:numerics}, and an independent high-precision check of the formulas of the paper, is openly available under the MIT license at \url{https://github.com/sarvarbek-zafar/w32-optimal-quadrature}~\cite{Repo}. The scripts \texttt{paper\_numerics.py} and \texttt{verify\_paper.py} reproduce the results in about one minute on a standard computer.
\item \textbf{Use of generative AI.} An AI assistant (Claude, Anthropic) was used as described in the Acknowledgements and in Section~\ref{sec:numerics}. It is not an author of this paper.
\item \textbf{Author contribution.} A.R. Hayotov: conceptualization, methodology, supervision, writing -- review and editing. S.Z. Polvonov: formal analysis, investigation, software, validation, visualization, writing -- original draft. All authors read and approved the final manuscript.
\end{itemize}


\end{document}